\RequirePackage{float}
\documentclass[pdflatex,sn-mathphys-num]{sn-jnl}%
\usepackage[T1]{fontenc}
\usepackage{graphicx}%
\graphicspath{{figures/}}
\usepackage{multirow}%
\usepackage{amsmath,amssymb,amsfonts}%
\usepackage{amsthm}%
\usepackage[title]{appendix}%
\usepackage{xcolor}%
\usepackage{textcomp}%
\usepackage{manyfoot}%
\usepackage{booktabs}%
\usepackage{algorithm}%
\usepackage{algorithmic}
\usepackage{listings}%
\usepackage{bm}

\theoremstyle{thmstyleone}%
\newtheorem{theorem}{Theorem}[section]%
\theoremstyle{thmstyletwo}%
\newtheorem{example}{Example}%
\newtheorem{remark}{Remark}%
\theoremstyle{thmstylethree}%
\newtheorem{lemma}{Lemma}[section]%
\newtheorem{corollary}{Corollary}[section]%
\newtheorem{definition}{Definition}[section]%
\newtheorem{assumption}{Assumption}[section]%

\newcommand{\Exp}{\mathbb{E}}

\DeclareMathOperator*{\argmin}{arg\,min}
\DeclareMathOperator*{\argmax}{arg\,max}

\begin{document}

\title[Component complexity of stochastic compositional minimax optimization]{Component complexity of proximal descent-ascent for stochastic compositional minimax optimization
}

\author{Mengyao Zhang\footnote{School of Mathematical Sciences, Dalian University of Technology, Dalian 116024, China. {\sl  Email}: myz@mail.dlut.edu.cn.}
\quad Jia Wu\footnote{School of Mathematical Sciences, Dalian University of Technology, Dalian 116024, China. {\sl  Email}: wujia@dlut.edu.cn. }\quad and \quad Shiqi Zheng \footnote{School of Mathematical Sciences, Dalian University of Technology, Dalian 116024, China. {\sl  Email}: 1227013101@qq.com.}}

\abstract{We study stochastic compositional minimax problems with convex regularizers. The outer function may be nonconvex in its first argument and is concave in the dual variable. We analyze the corrected stochastic compositional proximal gradient (CSCPG) method, which uses the same estimate of the inner expectation for both primal and dual updates. By separating the initial tracking error from accumulated sampling noise, we show that unit batches suffice from initialization onward if each tracking sample can be evaluated at two successive iterates. We measure stationarity using the Moreau envelope of the regularized primal value function. At a uniformly sampled primal iterate, we bound the expected squared norm of the envelope gradient by the square of the tolerance $\epsilon$. Given a uniform variance bound $\sigma_y^2$ for the stochastic dual gradient at the tracked input, CSCPG achieves this guarantee in $\mathcal O(\epsilon^{-6}+\sigma_y^2\epsilon^{-8})$ component evaluations. The bound reduces to $\mathcal O(\epsilon^{-6})$ when the dual noise standard deviation is at most proportional to the tolerance. Experiments show the correction reduces median tracking error in random function learning and predictive performance varies across four datasets in deep AUC maximization.}


\maketitle

\section{Introduction}\label{sec:intro}

Random function learning from distribution-driven data naturally gives rise to stochastic compositional minimax formulations. In this setting, the data describe the mean response of a target random function at a given input under a specified distribution. We seek a model whose mean responses approximate those of the target across a family of distributions, with accuracy measured at the worst-case input.

Let $X\subset\mathbb R^d$ be a compact input domain, let
$f^\circ:X\times\Xi\to\mathbb R$ be the target random function, and let
$\mathcal H$ be a class of candidate functions. An environment
$\theta\sim\mathbb Q$ specifies the distribution $\mathbb P_\theta$ of
the random argument $\xi$. For a loss function
$\ell:\mathbb R\to\mathbb R$, consider the learning problem
\begin{equation}\label{eq:sflp} \min_{f\in\mathcal H} \sup_{z\in X} \mathbb E_{\theta\sim\mathbb Q} \left[ \ell\left( \mathbb E_{\xi\sim\mathbb P_\theta}[f(z;\xi)] - \mathbb E_{\xi\sim\mathbb P_\theta}[f^\circ(z;\xi)] \right) \right].
\end{equation}
For each input $z$, the loss compares the two mean responses within each environment. The outer expectation averages these losses across environments, and the supremum over \(z\in X\) evaluates the worst-case discrepancy over the input domain.

Suppose that observations are available at inputs $z_1,\ldots,z_p$ and environments
$\theta_1,\ldots,\theta_T$. Let
$\phi^{j,t}=\mathbb E_{\xi\sim\mathbb P_{\theta_t}}
[f^\circ(z_j;\xi)]$ denote the observed target mean. For a random function $G(z,x;\xi)$ with parameter $x$ in a compact convex set
$\mathcal B\subset\mathbb R^n$, define its mean-response residual by
\(
g_{j,t}(x)
:=\mathbb E_{\xi\sim\mathbb P_{\theta_t}}
[G(z_j,x;\xi)]-\phi^{j,t}.
\)
With equal weights on the observed environments, an empirical counterpart of \eqref{eq:sflp} is
\begin{equation}\label{eq:ermf}
\min_{x\in\mathcal B}\ \max_{1\le j\le p}
\frac1T\sum_{t=1}^T \ell\bigl(g_{j,t}(x)\bigr).
\end{equation}
Writing $\Lambda_p=\{\lambda\in\mathbb R_+^p:
\sum_{j=1}^p\lambda_j=1\}$, we can equivalently express
\eqref{eq:ermf} as
\begin{equation}\label{eq:minmaxmodel}
  \min_{x\in\mathcal B}\ \max_{\lambda\in\Lambda_p}
  \sum_{j=1}^p \lambda_j
  \left[\frac1T\sum_{t=1}^T \ell\bigl(g_{j,t}(x)\bigr)\right].
\end{equation}
This formulation exhibits both features of interest. Each residual enters the loss through an expectation, and the objective is affine in the maximizing weights. When several inputs attain the same largest loss, the maximizing weights need not be unique. When the two largest losses are close, even a small error in estimating the mean responses can reverse their ranking. For a differentiable nonlinear loss, the same estimation error can also affect the primal descent direction.

Collecting the residuals $g_{j,t}(x)$ into a vector in $\mathbb R^{pT}$ gives an instance of the following regularized stochastic compositional minimax problem
\begin{equation}\label{eq:scmmo1}
\min_{x\in\operatorname{dom}\nu}\ \max_{y\in C}
\mathcal L(x,y),\qquad
\mathcal L(x,y):=f(g(x),y)-r(y)+\nu(x).
\end{equation}
The inner mapping $g:\mathbb R^n\to\mathbb R^q$, defined by \( g(x):=\mathbb E_\xi[g(x;\xi)] \), is continuously differentiable. The outer function \(f:\mathbb R^q\times\mathcal Y\to\mathbb R\), given by \(f(u,y):=\mathbb E_\zeta[f(u,y;\zeta)]\), is
continuously differentiable in its first argument and
concave in \(y\). \(\mathcal Y\subseteq\mathbb R^m\) is nonempty, closed, convex, and bounded. The functions \(\nu:\mathbb R^n\to\mathbb R\cup\{+\infty\}\) and \(r:\mathbb R^m\to\mathbb R\cup\{+\infty\}\) are proper, lower semicontinuous, and convex, with \(C:=\mathcal Y\cap\operatorname{dom}r\ne\varnothing\). A closed convex constraint set \(\mathcal X\) for the minimization variable can be incorporated by setting \(\nu=\bar\nu+\iota_{\mathcal X}\), where \(\bar\nu\) is proper, lower semicontinuous, and convex, and \(\mathcal X\cap\operatorname{dom}\bar\nu\ne\varnothing\). The random vectors $\xi$ and $\zeta$ take values in \(\Xi\) and \(\mathcal Z\).
We use $\mathcal L$ only on $\operatorname{dom}\nu\times C$. The primal objective extends by $+\infty$ outside $\operatorname{dom}\nu$.

In the random function learning problem~\eqref{eq:minmaxmodel}, we have $q=pT$, $m=p$, $y=\lambda$, $\mathcal Y=\Lambda_p$, $\nu=\iota_{\mathcal B}$, and $r=0$. In general, we allow $f(\cdot,y)$ to be nonconvex. Even when $f(\cdot,y)$ is convex, a nonlinear inner mapping $g$ can make $x\mapsto f(g(x),y)$ nonconvex.

Solving problem~\eqref{eq:scmmo1} presents three challenges. Evaluating the outer partial gradients at a sampled estimate of the inner expectation $g(x)$ can introduce bias in both the primal and dual directions. The maximization problem is concave in $y$ and may admit multiple solutions, which makes it difficult to control the dual iterates through their distance to a single maximizer. Under our assumptions, the regularized primal value function
\[
F(x)=\nu(x)+\max_{y\in C}\{f(g(x),y)-r(y)\}
\]
is weakly convex and can be nonsmooth due to the maximization over $y$ or the regularizer $\nu$. These features motivate the corrected stochastic compositional proximal gradient (CSCPG) method studied in this paper, which tracks the inner expectation and uses the tracked value in both updates.

We ask whether a proximal descent-ascent method with a two-point tracker can attain primal stationarity using a single tracking sample per update and a single sample at initialization, and how the total component cost depends on the sampling variance of the dual gradient at the tracked input. We count evaluations of the inner function, its Jacobian, and the two outer partial gradients separately. We assume that each tracking sample can be evaluated at two successive primal iterates and count both evaluations. Proximal operations are reported separately.

\subsection{Related work}

The Moreau envelope gradient norm is a standard stationarity measure for weakly convex objectives~\cite{davis2019stochastic,drusvyatskiy2019efficiency,rafique2022weakly}. In nonconvex-concave minimax optimization, it remains applicable when multiple dual maximizers make the primal value function nonsmooth. For smooth couplings, Lin et al.~\cite{lin2025two} control the maximization gap by using a faster dual timescale. They establish Moreau stationarity in $\mathcal O(\epsilon^{-6})$ deterministic gradient evaluations or $\mathcal O(\epsilon^{-8})$ stochastic gradient evaluations at fixed positive variance. Bo\c{t} and B\"ohm~\cite{boct2023alternating} extend the proximal descent-ascent analysis to convex regularizers in both variables with an unbiased coupling oracle. More recently, Zhang et al.~\cite{zhangxu2026leading} obtain an $\mathcal O(\epsilon^{-3})$ leading-order deterministic bound for optimization stationarity by combining damped projected extragradient updates with a moving proximal center.

For stochastic access to the gradient of the coupling, SAPD+~\cite{zhang2022sapd+} and SPDE~\cite{zhang2026spdev2} obtain $\mathcal O(\epsilon^{-6})$ oracle bounds for primal Moreau stationarity under their respective smoothness assumptions and stationarity criteria. Song and Xu~\cite{songxu2026lower} establish a stochastic lower-bound term of order $\sigma^2\epsilon^{-6}$ for zero-respecting algorithms with same-sample access to an unbiased, mean-square smooth gradient oracle. These results concern direct access to coupling gradients and do not account for the cost of estimating an inner expectation.

Other methods target stationarity of the primal-dual pair. Aybat et al.~\cite{aybat2026sgdab} combine backtracking with dual regularization under general concavity. Their SGDA-B method gives a high-probability $\widetilde{\mathcal O}(\epsilon^{-7})$ oracle bound for the joint proximal-gradient residual. For finite-sum problems, Jiang et al.~\cite{jiang2025single} use probabilistic full-gradient refreshes in PVR-SGDA to attain $\epsilon$-game stationarity in expectation within $\mathcal O(\epsilon^{-4})$ iterations. These results concern direct access to the coupling or its finite-sum terms. In~\eqref{eq:scmmo1}, even unbiased component oracles generally yield biased coupling directions once the inner expectation is replaced by a tracked value.

Auxiliary estimates of inner expectations are standard in stochastic compositional minimization~\cite{wang2017stochastic,ghadimi2020single,jiang2022optimal,balasubramanian2022stochastic,liu2023stochastic,zhao2024distributed,gao2024doubly}.
In particular, Chen et al.~\cite{chen2021solving} use a stochastic correction based on evaluations of the same sample at two successive iterates to account for the change in the inner expectation.

Gao et al.~\cite{gao2021convergence} analyze SCGDA by tracking the inner expectation and its Jacobian and controlling the distance to the unique maximizer under strong dual concavity.
They obtain $\mathcal O(\kappa^4\epsilon^{-4})$ samples for primal value-function stationarity with batch sizes of the order of the iteration horizon, where $\kappa$ is the dual condition number.
Under strong dual concavity and sample Jacobian smoothness, Liu et al.~\cite{liu2024faster} use nested variance reduction in NSTORM to reach an expected primal value-gradient norm of at most $\epsilon$ with $\widetilde{\mathcal O}(\epsilon^{-3})$ samples for fixed $\kappa$ and two samples per iteration.
They also discuss an extension under a dual Polyak-{\L}ojasiewicz (PL) condition.
For multilevel compositions, Zhang and Gao~\cite{zhanggao2025multilevel} combine smoothing with variance reduction under a dual PL condition and obtain separate primal and dual gradient tolerances $(\epsilon,\epsilon/\sqrt{\kappa})$ in $\mathcal O(\kappa^{3/2}\epsilon^{-3})$ iterations, with an initial batch of order $\sqrt{\kappa}/\epsilon$.
These guarantees exploit additional dual geometry. General concavity can leave the dual maximizer nonunique and the primal value function nonsmooth.

Under general dual concavity, Deng et al.~\cite{deng2025coda} establish Moreau stationarity for CODA-Primal, which addresses stochastic minimax problems with composition in the primal variable.
Basic CODA-Primal and CSCPG share the same corrected tracking recursion.
The variance-reduced variant CODA-Primal+ achieves an $\mathcal O(\epsilon^{-7})$ gradient complexity bound under additional sample smoothness assumptions and dual regularization~\cite{deng2025coda}.
For basic CODA-Primal, the parameter choice in Theorem~2 of~\cite{deng2025coda} yields an $\mathcal O(\epsilon^{-8})$ gradient complexity bound at fixed positive noise, with a tracking batch of order $\epsilon^{-4}$.
In their tracking error bound, decreasing the tracking weight alone does not reduce the contribution of inner sampling noise. This motivates a refined analysis of the tracking error with fixed batch sizes.

\subsection{Contributions}

The main contributions are as follows.
\begin{enumerate}
\item We prove that CSCPG, using one sample per batch including initialization, achieves an expected squared Moreau envelope gradient norm of at most $\epsilon^2$ at a uniformly sampled primal iterate in $\mathcal O(\epsilon^{-6}+\sigma_y^2\epsilon^{-8})$ component evaluations, where $\sigma_y^2$ is a supplied uniform bound on the dual sampling variance.
When $\sigma_y=\mathcal O(\epsilon)$, the bound reduces to $\mathcal O(\epsilon^{-6})$ even with stochastic inner values and primal directions (Corollary~\ref{cor:dual-noise-interpolation}).

\item We derive an averaged tracking error bound that allows the tracking weight to decrease with the target tolerance while keeping the tracking batch size fixed (Lemma~\ref{lem:average-tracking}).
By isolating the geometrically decaying initial error, we show that a single sample suffices for initialization even in the low-noise regime.
On the common problem class at fixed positive noise, our analysis reduces the upper bound on inner-value evaluations from $\mathcal O(\epsilon^{-12})$ under the basic CODA-Primal parameter choice to $\mathcal O(\epsilon^{-8})$ while preserving the $\mathcal O(\epsilon^{-8})$ gradient complexity.

\item We establish these guarantees under general dual concavity for an outer loss that may be nonconvex in its first argument and for nonsmooth convex regularizers on both sides, with the primal regularizer Lipschitz on its domain.
We control the maximization gap without requiring the dual gradient to be Lipschitz in the inner input.
Furthermore, only the component of dual sampling noise along feasible dual directions enters the complexity bound (Corollary~\ref{cor:projected-noise}).
\end{enumerate}

The remainder of this paper is organized as follows. Section~\ref{sec:Prelim} gives the notation and weak-convexity preliminaries. Section~\ref{sec:algo} establishes the properties of the regularized primal value function, defines Moreau stationarity, and presents CSCPG. Section~\ref{sec:converanaly} develops the convergence and component complexity bounds. Section~\ref{sec:numerexp} reports the numerical experiments, and Section~\ref{sec:conclusion} concludes the paper. The appendices provide the geometric proofs and the analysis with exact component evaluations.

\section{Preliminaries}\label{sec:Prelim}

We use the Euclidean norm for vectors and the spectral norm for matrices. For $h:\mathbb R^n\to\mathbb R\cup\{+\infty\}$, denote $\operatorname{dom}h=\{x:h(x)<+\infty\}$. Such a function is proper if its domain is nonempty. For a nonempty closed convex set $\mathcal X$, $\iota_{\mathcal X}$ denotes its indicator function, which is zero on $\mathcal X$ and $+\infty$ elsewhere. For $x\in\mathbb R^n$ and $S\subseteq\mathbb R^n$, we write $\operatorname{dist}(x,S)=\inf_{v\in S}\|x-v\|$.

For $\rho\geq0$, a proper lower semicontinuous function $h:\mathbb R^n\to\mathbb R\cup\{+\infty\}$ is $\rho$-weakly convex if $h+\frac{\rho}{2}\|\cdot\|^2$ is convex. For such a function and $x\in\operatorname{dom}h$, we define
\[
\partial h(x):=\partial\left(h+\frac{\rho}{2}\|\cdot\|^2\right)(x)-\rho x,
\]
where the subdifferential on the right-hand side is the convex subdifferential~\cite{rockafellar1998variational}. Equivalently, $v\in\partial h(x)$ if and only if
\[
h(z)\geq h(x)+\langle v,z-x\rangle-\frac{\rho}{2}\|z-x\|^2,
\qquad \forall z\in\mathbb R^n.
\]
For the coupling function $\phi(x,y):=f(g(x),y)$, we apply these definitions to $\phi(\cdot,y)$ for each fixed $y\in\mathcal Y$.

Unless otherwise stated, all problem parameters are held fixed in the complexity estimates. When the dependence on $\sigma_y$ is made explicit, the constants hidden in the $\mathcal O(\cdot)$ notation are independent of both $\epsilon$ and $\sigma_y$.

\section{Corrected stochastic compositional proximal gradient method}\label{sec:algo}

We first identify a common weak convexity bound for the smooth branches and for their regularized maximum. This bound fixes the scale of the Moreau stationarity criterion. We then describe which component samples are required to implement one simultaneous proximal descent and ascent step.

\subsection{Assumptions and properties}\label{subsec:Aloassum}
In this subsection, we introduce the assumptions used throughout the analysis and derive the basic properties of the associated max function. For \(x\in\mathbb R^n\) and \(y\in\mathcal Y\), let
\(
\Gamma(x,y):=\phi(x,y)-r(y).
\)
Then \(\mathcal L(x,y)=\Gamma(x,y)+\nu(x)\) on \(\operatorname{dom}\nu\times C\). The max function is given by
\[
\Phi(x):=\max_{y\in\mathcal Y}\Gamma(x,y)
=\max_{y\in C}\{f(g(x),y)-r(y)\},
\qquad x\in\mathbb R^n,
\]
and the solution set of the inner maximization problem is
\begin{equation}\label{eq:opsolumax}
Y(x):=\argmax_{y\in\mathcal Y}\Gamma(x,y)
=\{y^*\in C:\Phi(x)=\Gamma(x,y^*)\}.
\end{equation}
We denote the diameter of \(\mathcal Y\) by \(D_y:=\sup_{y,y'\in\mathcal Y}\|y-y'\|\).
The regularized primal objective is \(F:=\Phi+\nu\).

\begin{assumption}\label{assum:gmeansqlip}
For almost every $\xi$, the mapping
$g(\cdot;\xi):\mathbb R^n\to\mathbb R^q$
is differentiable. The expectation
$g(x):=\mathbb E_\xi[g(x;\xi)]$ is well defined for every $x\in\mathbb R^n$, and differentiation and expectation can be interchanged, i.e., \(\nabla g(x)=\mathbb E_\xi[\nabla g(x;\xi)]\). There exist constants $\ell_g,L_g>0$ such that, for all $x_1,x_2\in\mathbb R^n$,
\begin{align}
\mathbb E_{\xi}\big[\|g(x_1;\xi)-g(x_2;\xi)\|^2\big]
&\leq\ell_g^2\|x_1-x_2\|^2, \label{eq:gmeansqlip}\\
\|\nabla g(x_1)-\nabla g(x_2)\|
&\le L_g\|x_1-x_2\|.
\label{eq:nablagmeansqlip}
\end{align}
\end{assumption}
\begin{remark}\label{rem:deterministic-g-lip}
By Jensen's inequality and \eqref{eq:gmeansqlip}, \(\|g(x_1)-g(x_2)\|\leq\ell_g\|x_1-x_2\|\). Consequently, \(\|\nabla g(x)\|\leq\ell_g\) for every $x$. The Lipschitz continuity of $\nabla g$ further gives
\[
\|g(x_1)-g(x_2)-\nabla g(x_2)(x_1-x_2)\|
\le \frac{L_g}{2}\|x_1-x_2\|^2.
\]
\end{remark}

\begin{assumption}\label{assum:flip}
There exist constants \(\ell_f,L_f>0\) such that the following properties hold. For every \(y\in\mathcal Y\), the function \(f(\cdot,y):\mathbb R^q\to\mathbb R\) is continuously differentiable and \(\ell_f\)-Lipschitz continuous, uniformly in \(y\), i.e.,
\[
|f(u_1,y)-f(u_2,y)|\leq\ell_f\|u_1-u_2\|,\qquad\forall u_1,u_2\in\mathbb R^q.
\]
For every \(u\in\mathbb R^q\), the function \(f(u,\cdot)\) admits a differentiable extension to an open neighborhood of \(\mathcal Y\), is concave on \(\mathcal Y\), and has an \(L_f\)-Lipschitz continuous gradient on \(\mathcal Y\), uniformly in \(u\), i.e.,
\[
\|\nabla_yf(u,y_1)-\nabla_yf(u,y_2)\|\leq L_f\|y_1-y_2\|,\qquad\forall y_1,y_2\in\mathcal Y.
\]
\end{assumption}

\begin{assumption}[Lipschitz continuity of the outer primal gradient]
\label{assum:subgradLsmooth}
There exists $L_s>0$ such that
\[
\|\nabla_u f(u_1,y)-\nabla_u f(u_2,y)\|
\le L_s\|u_1-u_2\|,
\]
for all $u_1,u_2\in\mathbb R^q$ and $y\in\mathcal Y$.
\end{assumption}

Under the preceding assumptions, define
\begin{equation}
\rho_0:=\ell_fL_g+L_s\ell_g^2.
\label{eq:general-curvature}
\end{equation}
The following lemma shows that \(\rho_0\) is a uniform Lipschitz bound for the primal gradient of the composite function and hence a valid weak convexity bound. Throughout the stationarity and complexity analysis, we use a positive common weak convexity bound \(\rho\), taking \(\rho=\rho_0\) unless otherwise specified. When \(f(\cdot,y)\) is convex for every \(y\in\mathcal Y\), a smaller bound is available in Remark~\ref{rem:convex-outer-curvature}.

\begin{lemma}[Weak convexity and Lipschitz continuity of the composite function]\label{lem:weakconcompo}
Let Assumptions~\ref{assum:gmeansqlip}--\ref{assum:subgradLsmooth} hold. For every \(y\in\mathcal Y\), the composite function \(\phi(\cdot,y)\) is differentiable, with
\[
\nabla_x\phi(x,y)=\nabla g(x)^\top\nabla_u f(g(x),y).
\]
It is \(\ell_f\ell_g\)-Lipschitz continuous and \(\rho_0\)-weakly convex on \(\mathbb R^n\), uniformly in \(y\). Moreover, its gradient in \(x\) is uniformly \(\rho_0\)-Lipschitz continuous. In particular, for all \(x_1,x_2\in\mathbb R^n\),
\begin{equation}\label{eq:phi-weak-convexity}
\phi(x_1,y)\geq\phi(x_2,y)
+\langle\nabla_x\phi(x_2,y),x_1-x_2\rangle
-\frac{\rho_0}{2}\|x_1-x_2\|^2.
\end{equation}
For every \(x\in\mathbb R^n\), the function \(\phi(x,\cdot)\) is concave and has an \(L_f\)-Lipschitz gradient on \(\mathcal Y\).
\end{lemma}
The proof is given in Appendix~\ref{subsec:proof_lem_weakconcompo}.
Lemma~\ref{lem:weakconcompo} gives weak convexity and Lipschitz bounds that are uniform in \(y\). For \(y\in C\), subtracting the finite constant \(r(y)\) leaves these bounds unchanged. The next lemma establishes that the maximum defining \(\Phi\) is finite and attained, and that \(\Phi\) inherits both bounds.

\begin{lemma}[Weak convexity and Lipschitz continuity of the max function \(\Phi\)]\label{lem:Phiweakconvexlip}
Let Assumptions~\ref{assum:gmeansqlip}--\ref{assum:subgradLsmooth} hold. For every \(x\in\mathbb R^n\), \(\Phi(x)\) is finite and \(Y(x)\) is nonempty and compact. The function \(\Phi\) is \(\rho_0\)-weakly convex on \(\mathbb R^n\), and for all \(x_1,x_2\in\mathbb R^n\) and \(y_2\in Y(x_2)\),
\begin{equation}\label{eq:Phi-weak-convexity}
\Phi(x_1)\geq\Phi(x_2)+\langle \nabla_x\phi(x_2,y_2),x_1-x_2\rangle-\frac{\rho_0}{2}\|x_1-x_2\|^2.
\end{equation}
Moreover, \(\Phi\) is \(\ell_f\ell_g\)-Lipschitz continuous on \(\mathbb R^n\), namely,
\begin{equation}\label{eq:Phi-Lipschitz}
|\Phi(x_1)-\Phi(x_2)|\leq\ell_f\ell_g\|x_1-x_2\|,\qquad\forall x_1,x_2\in\mathbb R^n.
\end{equation}
Consequently, \(F=\Phi+\nu\) is proper, lower semicontinuous, and \(\rho_0\)-weakly convex.
\end{lemma}
The proof is given in Appendix~\ref{subsec:proof_lem_Phiweakconvexlip}.

\begin{remark}\label{rem:convex-outer-curvature}
Under the assumptions of Lemmas~\ref{lem:weakconcompo} and~\ref{lem:Phiweakconvexlip}, suppose further that \(f(\cdot,y)\) is convex for every \(y\in\mathcal Y\). Then \(\rho_0\) in \eqref{eq:phi-weak-convexity} and \eqref{eq:Phi-weak-convexity} can be replaced by \(\rho_{\rm cvx}:=\ell_fL_g\). Indeed, fix \(x,z\in\mathbb R^n\) and \(y\in\mathcal Y\), and set \(w:=\nabla_u f(g(z),y)\). By convexity, the remainder bound in Remark~\ref{rem:deterministic-g-lip}, and \(\|w\|\leq\ell_f\),
\[
\begin{aligned}
\phi(x,y)
&\geq\phi(z,y)+\langle w,g(x)-g(z)\rangle\\
&\geq\phi(z,y)+\langle\nabla_x\phi(z,y),x-z\rangle
-\frac{\ell_fL_g}{2}\|x-z\|^2.
\end{aligned}
\]
As in the proof of Lemma~\ref{lem:Phiweakconvexlip}, this weak convexity bound carries over to \(\Phi=\max_{y\in C}\{\phi(\cdot,y)-r(y)\}\) and \(F=\Phi+\nu\). The uniform Lipschitz bound for \(\nabla_x\phi(\cdot,y)\) remains \(\rho_0\). The subsequent stationarity and complexity results hold for any positive \(\rho\geq\rho_{\rm cvx}\) under their respective assumptions, with the same dependence on \(\epsilon\).
\end{remark}

Since \(\Phi\) is finite on \(\mathbb R^n\), we have \(\operatorname{dom}F=\operatorname{dom}\nu\), and problem~\eqref{eq:scmmo1} is equivalent to \(\min_{x\in\mathbb R^n}F(x)\).
\begin{remark}\label{rem:Danskin-Phi}
By Lemma~\ref{lem:Phiweakconvexlip} and the characterization of the subdifferential in Section~\ref{sec:Prelim}, we have, for every \(x\in\mathbb R^n\),
\[
\operatorname{conv}\{\nabla_x\phi(x,y):y\in Y(x)\}
\subseteq\partial\Phi(x),
\]
which is a Danskin-type inclusion (see also~\cite{boct2023alternating}). Moreover, the \(\ell_f\ell_g\)-Lipschitz continuity of \(\Phi\) implies that
\[
\|v\|\leq\ell_f\ell_g,\qquad \forall v\in\partial\Phi(x).
\]
\end{remark}
We aim to find an approximate stationary point of the regularized primal objective \(F=\Phi+\nu\). Since \(\Phi+\frac{\rho}{2}\|\cdot\|^2\) is convex and continuous on \(\mathbb R^n\), the convex subdifferential sum rule gives
\[
\partial F(x)=\partial\Phi(x)+\partial\nu(x),
\qquad x\in\operatorname{dom}F.
\]
A point \(x^*\in\operatorname{dom}F\) is stationary if \(0\in\partial F(x^*)\). Following Davis and Drusvyatskiy~\cite{davis2019stochastic}, we use the gradient of the Moreau envelope to measure approximate stationarity.

\begin{lemma}[Properties of the Moreau envelope]\label{lem:moreausmooth}
Let \(F\) be proper, lower semicontinuous, and \(\rho\)-weakly convex, as established in Lemma~\ref{lem:Phiweakconvexlip}. For \(\lambda>0\) with \(\lambda\rho<1\), define
\[
F_\lambda(x)
:=\min_{z\in\mathbb R^n}
\left\{F(z)+\frac{1}{2\lambda}\|z-x\|^2\right\},
\qquad
\operatorname{prox}_{\lambda F}(x)
=\argmin_{z\in\mathbb R^n}
\left\{F(z)+\frac{1}{2\lambda}\|z-x\|^2\right\}.
\]
Then \(\operatorname{prox}_{\lambda F}(x)\) is single-valued on \(\mathbb R^n\), and \(F_\lambda\) is continuously differentiable with
\begin{equation}\label{eq:Moreau-gradient}
\nabla F_\lambda(x)
=\lambda^{-1}\left(
x-\operatorname{prox}_{\lambda F}(x)\right).
\end{equation}
The gradient \(\nabla F_\lambda\) is Lipschitz continuous with constant
\(L_\lambda=\max\{\lambda^{-1},\frac{\rho}{1-\lambda\rho}\}\). In particular, for \(\rho >0\) and \(\lambda=1/(2\rho)\), the gradient is \(2\rho\)-Lipschitz continuous. Moreover, for
\(\hat x:=\operatorname{prox}_{\lambda F}(x)\),
\begin{equation}\label{eq:Moreau-stationarity}
\|x-\hat x\|
=\lambda\|\nabla F_\lambda(x)\|,
\qquad
\nabla F_\lambda(x)\in\partial F(\hat x).
\end{equation}
Consequently, \(\operatorname{dist}(0,\partial F(\hat x)) \le\|\nabla F_\lambda(x)\|\).
\end{lemma}

The proof is given in Appendix~\ref{subsec:proof_lem_moreausmooth}. For related minimax stationarity criteria see \cite{lin2020near,lin2025two}.

We fix \(\lambda\in(0,\rho^{-1})\). The choice \(\lambda=1/(2\rho)\) will be used in the complexity analysis.
\begin{definition}[\(\epsilon\)-stationary point]\label{def:eps-stationary}
Given \(\epsilon\geq 0\), a point \(x\in\mathbb R^n\) is called an
\(\epsilon\)-stationary point of \(F\) (with respect to \(\lambda\)) if \(\|\nabla F_\lambda(x)\|\leq\epsilon\).
\end{definition}
By Lemma~\ref{lem:moreausmooth}, if \(x\) is an \(\epsilon\)-stationary point of \(F\), then its proximal point \(\hat x:=\operatorname{prox}_{\lambda F}(x)\) satisfies \(\|x-\hat x\|\leq\epsilon\lambda\) and
\(\operatorname{dist}(0,\partial F(\hat x))\leq\epsilon\). In particular, when \(\epsilon=0\), we have \(x=\hat x\) and \(0\in\partial F(x)\). For a random output \(x^\tau\), we seek the guarantee
\(\mathbb E\|\nabla F_\lambda(x^\tau)\|^2\le\epsilon^2\), where the expectation is taken over the algorithmic sampling and the choice of \(\tau\).

\begin{assumption}[Lower boundedness]\label{assum:lowbound}
The primal objective function \(F\) is bounded from below, namely, $F^*:=\inf_{x\in\mathbb R^n}F(x)>-\infty$.
\end{assumption}
By the definition of the Moreau envelope,
\[
F^*\leq F_\lambda(x)\leq F(x),\qquad x\in\operatorname{dom}\nu.
\]
Thus, the initial gap \(F_\lambda(x^0)-F^*\) is finite for any \(x^0\in\operatorname{dom}\nu\). We impose lower boundedness only on the regularized primal objective \(F\).
\begin{assumption}[Lipschitz continuity of the primal regularizer]
\label{assum:nulip}
There exists \(L_\nu\ge 0\) such that
\[
|\nu(x)-\nu(z)|\le L_\nu\|x-z\|,
\qquad x,z\in\operatorname{dom}\nu.
\]
\end{assumption}
This assumption includes \(\nu=\iota_{\mathcal X}\) for a nonempty closed convex set \(\mathcal X\), with \(L_\nu=0\). For \(x\in\operatorname{dom}\nu\) and \(\gamma>0\), let \(p:=\operatorname{prox}_{\gamma\nu}(x)\). By proximal optimality, \((x-p)/\gamma\in\partial\nu(p)\). The subgradient inequality and Assumption~\ref{assum:nulip} give
\[
\gamma^{-1}\|x-p\|^2\le \nu(x)-\nu(p)\le L_\nu\|x-p\|.
\]
It follows that \(\|\operatorname{prox}_{\gamma\nu}(x)-x\|\le \gamma L_\nu\). This estimate will be used to bound the displacement of successive primal iterates.

\subsection{The CSCPG algorithm}\label{susec:CSCPGalg}

In this subsection, we present the corrected stochastic compositional proximal gradient (CSCPG) algorithm for solving~\eqref{eq:scmmo1}. Evaluating the outer partial gradients at a sampled estimate of \(g(x)\) generally introduces bias in both the primal and dual directions. To address this difficulty, CSCPG evaluates each tracking sample at two successive primal iterates and uses the resulting estimate of the inner expectation in both proximal updates. We first state the oracle and sampling assumptions.

\begin{assumption}[Unbiased oracles and sampling] \label{assum:unbias}
For almost every \(\zeta\), the partial gradients \(\nabla_u f(u,y;\zeta)\) and \(\nabla_y f(u,y;\zeta)\) exist for all \(u\in\mathbb R^q\) and \(y\in\mathcal Y\), with the latter defined through a differentiable extension to an open neighborhood of \(\mathcal Y\). The partial gradient estimators are integrable at each query point and satisfy
\[
\mathbb E_\zeta[\nabla_u f(u,y;\zeta)]= \nabla_u f(u,y),
\qquad
\mathbb E_\zeta[\nabla_y f(u,y;\zeta)]=\nabla_y f(u,y).
\]
All component mappings are jointly measurable in their arguments and samples. The initial points are deterministic, and the initialization batch consists of \(B_{\rm init}\) i.i.d.\ inner samples.

At each iteration, \(B\) i.i.d.\ inner samples are drawn independently of the past and reused at both primal points in the tracking update. The primal gradient batch consists of \(M\) i.i.d.\ pairs of independent inner and outer samples, and the dual gradient batch consists of \(N\) i.i.d.\ outer samples. All inner and outer samples follow the laws of \(\xi\) and \(\zeta\), respectively. Each gradient batch is drawn independently of the past and the current tracking batch. The two gradient batches may share outer samples.
\end{assumption}

\begin{assumption}[Bounded variance]\label{assum:boundvar}
There exist constants $\sigma_g,\sigma_y \ge 0$ such that
\begin{align}
\Exp_{\xi}[\| g(x; \xi) - g(x)\|^2] &\leq \sigma_g^2, \label{eq:bvbsigmapsi} \\
\mathbb E_{\zeta}[\| \nabla_y f(u,y;\zeta)-\nabla_y f(u,y)\|^2] & \leq \sigma_y^2, \label{eq:bv-y}
\end{align}
for all \(x\in\operatorname{dom}\nu\), \(u\in\mathbb R^q\), and \(y\in\mathcal Y\).
\end{assumption}
\begin{assumption}[Bounded second moment]\label{assum:boundgrad}
There exist constants $C_g, C_f> 0$ such that
\begin{align}
\Exp_{\xi}[\|\nabla g(x; \xi) \|^2] &\leq C_g^2,  \label{eq:bgradg} \\
\Exp_{\zeta}[\| \nabla_u f(u,y;\zeta) \|^2] &\leq C_f^2, \label{eq:bvbgradf}
\end{align}
for all \(x\in\operatorname{dom}\nu\), \(u\in\mathbb R^q\), and \(y\in\mathcal Y\).
\end{assumption}
In the primal gradient estimator, \(\nabla g(x;\xi)\) may be replaced by a measurable random Jacobian estimator \(J(x;\omega)\) satisfying
\[
\mathbb E_\omega[J(x;\omega)]=\nabla g(x),
\qquad
\mathbb E_\omega\|J(x;\omega)\|^2\leq C_g^2,
\]
for all \(x\in\operatorname{dom}\nu\), with independent samples of \(\omega\) drawn according to the same independence requirements as the inner samples in the primal gradient batch. This covers the row-sampling scheme used in Section~\ref{sec:numerexp}.

For the sample Jacobian \(\nabla g(x;\xi)\), Assumption~\ref{assum:gmeansqlip} and Fatou's lemma applied to the difference quotients along each coordinate direction \(e_i\) yield \(\mathbb E_\xi\|\nabla g(x;\xi)e_i\|^2\leq\ell_g^2\). Summing over \(i\) gives \(\mathbb E_\xi\|\nabla g(x;\xi)\|^2\leq n\ell_g^2\). We retain \(C_g\) to accommodate a sharper bound or an alternative Jacobian estimator.

The variance bound in Assumption~\ref{assum:boundvar} bounds the fluctuations of the stochastic dual gradient at each fixed input \((u,y)\). For an unbiased dual oracle \(\widehat w\),
\[
\mathbb E\|\widehat w\|^2=\|\nabla_yf(u,y)\|^2
+\mathbb E\|\widehat w-\nabla_yf(u,y)\|^2.
\]
A uniform bound on the variance can therefore hold even when the dual gradient is unbounded.
\begin{example}\label{ex:dual-variance-separation}
Let \(\mathcal Y=[-1,1]\), \(\nu(x)=\kappa|x|\) with \(\kappa>0\), and \(r(y)=|y|\). Let \(\xi\) and \(\zeta\) be independent bounded random variables with zero mean and variances \(\sigma_g^2\) and \(\sigma_y^2\), respectively. Consider
\[
g(x)=x+2\sin x,\qquad g(x;\xi)=g(x)+\xi,
\]
\[
f(u,y;\zeta)=\sqrt{1+u^2}+\sin u+(u+\zeta)y.
\]
The preceding assumptions hold with \(\ell_g=C_g=3\), \(L_g=2\), \(\ell_f=C_f=3\), \(L_s=2\), \(L_\nu=\kappa\), and any \(L_f>0\). The outer function is nonconvex in \(u\), since \(f_{uu}(\pi/2,y)=(1+\pi^2/4)^{-3/2}-1<0\), and affine in \(y\). The stochastic dual gradient \(u+\zeta\) has constant variance \(\sigma_y^2\), whereas its second moment \(u^2+\sigma_y^2\) is unbounded.

The regularized primal objective is
\[
F(x)=\kappa|x|+\sqrt{1+g(x)^2}+\sin(g(x))+(|g(x)|-1)_+\geq0.
\]
When \(g(x)=1\), every \(y\in[0,1]\) is a maximizer. Moreover, at \(x_*=2\pi/3\), we have \(g'(x_*)=0\) and \(g_*:=g(x_*)>1\), so
\[
F''(x_*)=-\sqrt 3\left(1+\frac{g_*}{\sqrt{1+g_*^2}}+\cos g_*\right)<0 .
\]
Thus, \(F\) is nonconvex, and the example accommodates both zero and positive dual sampling variance.
\end{example}

Even when the individual component estimators are unbiased, evaluating the outer gradient at a sampled inner value generally introduces bias. Indeed, let \(\xi\) and \(\xi'\) be independent copies of the inner sample, both independent of \(\zeta\). Then
\[
\mathbb E_{\xi,\xi',\zeta}
\big[\nabla g(x;\xi)^\top\nabla_u f(g(x;\xi'),y;\zeta)\big]
=\nabla g(x)^\top\mathbb E_{\xi'}[\nabla_u f(g(x;\xi'),y)],
\]
which need not equal \(\nabla_x\phi(x,y)\). The same difficulty may arise when estimating \(\nabla_y f(g(x),y)\).

To reduce the error caused by replacing \(g(x^k)\) with a sampled inner value, we adopt the corrected inner-function tracker of~\cite{chen2021solving}. At the beginning of iteration \(k\), \(u^k\) estimates \(g(x^{k-1})\), with \(x^{-1}=x^0\). Using the same batch of inner samples at \(x^k\) and \(x^{k-1}\), the algorithm updates \(u^{k+1}\) to track \(g(x^k)\). For an inner batch \(\mathcal B=(\xi_i)_{i=1}^{b}\), let \(g_{\mathcal B}(x):=b^{-1}\sum_{i=1}^{b}g(x;\xi_i)\).
All random elements are defined on a probability space \((\Omega,\mathcal F,\mathbb P)\). Let \(\{\mathcal F_k\}_{k\geq0}\) be the filtration generated by the samples drawn before iteration \(k\), with
\(
\mathcal F_0:=\sigma(\mathcal B_{\rm init})
\)
and
\[
\mathcal F_k:=\sigma\big(\mathcal B_{\rm init},\{\mathcal B_j,\mathcal M_j,\mathcal N_j:0\leq j<k\}\big),\qquad k\geq1.
\]
Thus, \(x^k\), \(y^k\), and \(u^k\) are \(\mathcal F_k\)-measurable. Define
\(
\mathcal H_k:=\mathcal F_k\vee\sigma(\mathcal B_k),
\)
so that \(u^{k+1}\) is \(\mathcal H_k\)-measurable. Under Assumption~\ref{assum:unbias}, the tracking batch \(\mathcal B_k\) is independent of \(\mathcal F_k\), and each of the gradient batches \(\mathcal M_k\) and \(\mathcal N_k\) is independent of \(\mathcal H_k\).

Algorithm~\ref{alg:CSCPG} summarizes the resulting single-loop procedure. Using the updated estimate \(u^{k+1}\), the algorithm constructs the primal direction \(\tilde v^k\) and the dual direction \(\tilde w^k\) for proximal gradient descent and ascent, respectively. Both updates start from \((x^k,y^k)\) and are performed simultaneously. Since both directions use \(u^{k+1}\), the tracking error affects both updates.
The outer samples may be shared by setting \(\bar\zeta_i^k=\zeta_i^k\) when \(M=N\). The algorithm performs \(K+1\) updates and returns a primal iterate chosen uniformly from \(x^1,\ldots,x^K\).

\begin{algorithm}[!htbp]
\caption{CSCPG: Corrected Stochastic Compositional Proximal Gradient}
\label{alg:CSCPG}
\begin{algorithmic}[1]
\STATE \textbf{Input.} Initial points \(x^0\in\operatorname{dom}\nu\) and \(y^0\in C\), step sizes \(\eta_x,\eta_y>0\), positive integers \(B_{\rm init},B,M,N,K\), and deterministic tracking weights \(\beta_0,\ldots,\beta_K\in(0,1]\).
\STATE \textbf{Initialization.} Set \(x^{-1}=x^0\). Draw a batch \(\mathcal B_{\rm init}\) of \(B_{\rm init}\) i.i.d.\ inner samples and set
\[
u^0=g_{\mathcal B_{\rm init}}(x^0)
:=\frac1{B_{\rm init}}
\sum_{i=1}^{B_{\rm init}}g(x^0;\xi_i^{\rm init}).
\]
\FOR{\(k=0,1,\ldots,K\)}
\STATE Draw a fresh batch \(\mathcal B_k=(\xi_i^k)_{i=1}^{B}\) of inner samples. Using the same batch at \(x^k\) and \(x^{k-1}\), update
\begin{equation}\label{eq:ugtrack}
u^{k+1} = g_{\mathcal B_k}(x^k) +(1-\beta_k) ( u^k-g_{\mathcal B_k}(x^{k-1}) ).
\end{equation}
\STATE Draw a batch \(\mathcal M_k=\big((\tilde\xi_i^k,\zeta_i^k)\big)_{i=1}^{M}\) according to Assumption~\ref{assum:unbias} and compute the primal direction
\begin{equation}\label{eq:vcomgrad}
\tilde v^k = \frac{1}{M} \sum_{i=1}^{M} \nabla g(x^k;\tilde{\xi}_i^k)^\top \nabla_u f(u^{k+1},y^k;\zeta_i^k).
\end{equation}
\STATE Draw a batch \(\mathcal N_k=(\bar\zeta_i^k)_{i=1}^{N}\) of outer samples, possibly sharing the outer samples of \(\mathcal M_k\) when \(M=N\), and compute the dual direction
\begin{equation}\label{eq:wgrady}
\tilde w^k = \frac{1}{N} \sum_{i=1}^{N} \nabla_y f(u^{k+1},y^k;\bar\zeta_i^k).
\end{equation}
\STATE Perform the simultaneous proximal updates
\begin{equation}\label{eq:xproxgrad}
x^{k+1} = \operatorname{prox}_{\eta_x\nu} \left( x^k-\eta_x\tilde v^k \right),
\end{equation}
\begin{equation}\label{eq:yproxgrad}
y^{k+1} = \operatorname{prox}_{\eta_y(r+\iota_{\mathcal Y})} \left( y^k+\eta_y\tilde w^k \right).
\end{equation}
\ENDFOR
\STATE \textbf{Output.} Draw \(\tau\) uniformly from \(\{1,\ldots,K\}\), independently of all samples, and return \(x^\tau\).
\end{algorithmic}
\end{algorithm}

\section{Convergence Analysis}\label{sec:converanaly}

We first establish bounds on the tracking error and the displacement of successive primal iterates. We then derive a descent estimate for the Moreau envelope that separates the primal sampling noise from the bias induced by the tracking error. On the dual side, we control the maximization gap by comparing function values. Combining these estimates yields a bound on the expected squared norm of the Moreau envelope gradient.

\subsection{Tracking and proximal descent}
\begin{lemma}\label{lem:uerrorbound}
Let Assumptions~\ref{assum:gmeansqlip}, \ref{assum:unbias}, and \ref{assum:boundvar} hold, and let the weights \(\beta_k\in(0,1]\) be deterministic. Then, with \(x^{-1}=x^0\), the iterates generated by Algorithm~\ref{alg:CSCPG} satisfy, for all \(k=0,\ldots,K\),
\begin{align}\label{eq:uerrorbound}
\mathbb E [\|u^{k+1}-g(x^k)\|^2 ]
&\leq (1-\beta_k)^2 \mathbb E [\|u^k-g(x^{k-1})\|^2 ] \nonumber\\
&\quad + \frac{2(1-\beta_k)^2\ell_g^2}{B} \mathbb E [\|x^k-x^{k-1}\|^2 ] + \frac{2\beta_k^2\sigma_g^2}{B}.
\end{align}
\end{lemma}
\begin{proof}
Denote \(e^k:=u^k-g(x^{k-1})\), \(\varepsilon_g^k:=g_{\mathcal B_k}(x^k)-g(x^k)\), and
\[
\Delta_g^k:=g_{\mathcal B_k}(x^k)-g_{\mathcal B_k}(x^{k-1})-\big(g(x^k)-g(x^{k-1})\big).
\]
Using \(g_{\mathcal B_k}(x^{k-1})-g(x^{k-1})=\varepsilon_g^k-\Delta_g^k\) and the update \eqref{eq:ugtrack}, we obtain
\[
u^{k+1}-g(x^k)=(1-\beta_k)e^k+\theta^k,\qquad
\theta^k:=(1-\beta_k)\Delta_g^k+\beta_k\varepsilon_g^k .
\]
Since \(x^k\), \(x^{k-1}\), and \(u^k\) are \(\mathcal F_k\)-measurable and \(\mathcal B_k\) is independent of \(\mathcal F_k\), both \(\Delta_g^k\) and \(\varepsilon_g^k\) have zero conditional mean given \(\mathcal F_k\). Hence, \(\mathbb E[\theta^k\mid\mathcal F_k]=0\). Using the \(\mathcal F_k\)-measurability of \(e^k\) and Young's inequality, we obtain
\[
\begin{aligned}
&\mathbb E\big[\|u^{k+1}-g(x^k)\|^2\mid\mathcal F_k\big]\\
&=(1-\beta_k)^2\|e^k\|^2+\mathbb E\big[\|\theta^k\|^2\mid\mathcal F_k\big] \\
&\leq(1-\beta_k)^2\|e^k\|^2+2(1-\beta_k)^2\,\mathbb E\big[\|\Delta_g^k\|^2\mid\mathcal F_k\big]
+2\beta_k^2\,\mathbb E\big[\|\varepsilon_g^k\|^2\mid\mathcal F_k\big].
\end{aligned}
\]
Conditional on \(\mathcal F_k\), each of \(\Delta_g^k\) and \(\varepsilon_g^k\) is an average of \(B\) i.i.d.\ zero-mean random vectors. By the variance formula for independent sample averages, together with \eqref{eq:gmeansqlip} and \eqref{eq:bvbsigmapsi}, we have
\[
\begin{aligned}
\mathbb E[\|\Delta_g^k\|^2\mid\mathcal F_k]
&\leq\frac1B\mathbb E_\xi\|g(x^k;\xi)-g(x^{k-1};\xi)\|^2
\leq\frac{\ell_g^2}{B}\|x^k-x^{k-1}\|^2,\\
\mathbb E[\|\varepsilon_g^k\|^2\mid\mathcal F_k]
&\leq\frac{\sigma_g^2}{B}.
\end{aligned}
\]
Substituting these bounds and taking expectations yields \eqref{eq:uerrorbound}.
\end{proof}

Using the same batch at both primal points in \eqref{eq:ugtrack} controls the variance of the correction term. To see this, suppose that \(x^k=x^{k-1}=x\) and let \(v(x)=\mathbb E_\xi\|g(x;\xi)-g(x)\|^2\). The conditional second moment of \(\theta^k\) is then \(\beta_k^2v(x)/B\), whereas two independent batches would give \([1+(1-\beta_k)^2]v(x)/B\). The latter need not vanish as \(\beta_k\to0\). The next lemma bounds the primal displacement appearing in \eqref{eq:uerrorbound}.

\begin{lemma}\label{lem:xkgapbound}
Let Assumptions~\ref{assum:nulip}, \ref{assum:unbias}, and \ref{assum:boundgrad} hold. Then the iterates generated by Algorithm~\ref{alg:CSCPG} satisfy \(x^k\in\operatorname{dom}\nu\) and
\begin{align}\label{eq:xkgapbound}
\mathbb E[\|x^{k+1}-x^k\|^2]
\leq 2\eta_x^2(C_g^2C_f^2+L_\nu^2),\qquad k=0,\ldots,K.
\end{align}
With \(x^{-1}=x^0\), the same bound holds for \(\mathbb E\|x^k-x^{k-1}\|^2\).
\end{lemma}

\begin{proof}
Since \(x^0\in\operatorname{dom}\nu\) and the proximal mapping of \(\nu\) takes values in \(\operatorname{dom}\nu\), all primal iterates belong to \(\operatorname{dom}\nu\). By the nonexpansiveness of the proximal mapping and the displacement bound following Assumption~\ref{assum:nulip},
\[
\begin{aligned}
\|x^{k+1}-x^k\|
&\leq \|\operatorname{prox}_{\eta_x\nu}(x^k-\eta_x\tilde v^k)
-\operatorname{prox}_{\eta_x\nu}(x^k)\|
+\|\operatorname{prox}_{\eta_x\nu}(x^k)-x^k\|\\
&\leq \eta_x\|\tilde v^k\|+\eta_x L_\nu.
\end{aligned}
\]
Consequently,
\(
\|x^{k+1}-x^k\|^2\leq 2\eta_x^2\big(\|\tilde v^k\|^2+L_\nu^2\big).
\)

Let
\[
Z_i^k:=\nabla g(x^k;\tilde\xi_i^k)^\top\nabla_u f(u^{k+1},y^k;\zeta_i^k),
\qquad i=1,\ldots,M,
\]
so that \(\tilde v^k=M^{-1}\sum_{i=1}^M Z_i^k\). Conditional on \(\mathcal H_k\), the query points \(x^k\), \(y^k\), and \(u^{k+1}\) are fixed. By the independence of the inner and outer samples within each pair and Assumption~\ref{assum:boundgrad},
\[
\begin{aligned}
\mathbb E[\|Z_i^k\|^2\mid\mathcal H_k]
&\leq\mathbb E[\|\nabla g(x^k;\tilde\xi_i^k)\|^2\mid\mathcal H_k]
\cdot\mathbb E[\|\nabla_u f(u^{k+1},y^k;\zeta_i^k)\|^2\mid\mathcal H_k]\\
&\leq C_g^2C_f^2.
\end{aligned}
\]
Jensen's inequality therefore gives
\[
\mathbb E[\|\tilde v^k\|^2\mid\mathcal H_k]
\leq\frac1M\sum_{i=1}^M\mathbb E[\|Z_i^k\|^2\mid\mathcal H_k]
\leq C_g^2C_f^2.
\]
Taking expectations yields \eqref{eq:xkgapbound}.
\end{proof}

For \(0<\lambda<\rho^{-1}\), let \(\hat x^k:=\operatorname{prox}_{\lambda F}(x^k)\). The following lemma gives an equivalent proximal representation of \(\hat x^k\), which allows us to compare it with the stochastic proximal update \(x^{k+1}\).

\begin{lemma}\label{lem:proxrepresent}
Let Assumptions~\ref{assum:gmeansqlip}--\ref{assum:subgradLsmooth} hold, and let \(0<\lambda<\rho^{-1}\). For \(x^k\in\operatorname{dom}\nu\), there exist \(s^k\in\partial\Phi(\hat x^k)\) and \(q^k\in\partial\nu(\hat x^k)\) such that
\(
\lambda^{-1}(x^k-\hat x^k)=s^k+q^k.
\)
Moreover, for any \(\eta_x>0\),
\begin{align}\label{eq:moreau-prox-representation}
\hat x^k=\operatorname{prox}_{\eta_x\nu}
\left(\eta_x\lambda^{-1}x^k-\eta_xs^k+(1-\eta_x\lambda^{-1})\hat x^k\right).
\end{align}
Consequently, the update \eqref{eq:xproxgrad} in Algorithm~\ref{alg:CSCPG} satisfies
\begin{align}\label{eq:xk1-hatk-bound}
\|x^{k+1}-\hat x^k\|\leq\|(1-\eta_x\lambda^{-1})(x^k-\hat x^k)-\eta_x(\tilde v^k-s^k)\|.
\end{align}
In particular, if \(\lambda=1/(2\rho)\) and \(0<\eta_x\leq1/(2\rho)\), then \(b:=1-2\rho\eta_x\in[0,1)\) and
\begin{align}\label{eq:xk1-hatk-bound-lambda}
\|x^{k+1}-\hat x^k\|\leq\|b(x^k-\hat x^k)-\eta_x(\tilde v^k-s^k)\|.
\end{align}
\end{lemma}
The proof is given in Appendix~\ref{subsec:proof_lem_proxrepresent}.

\begin{lemma}[Descent of the Moreau envelope]
\label{lem:variance-sensitive}
Let Assumptions~\ref{assum:gmeansqlip}--\ref{assum:boundgrad} hold. Set \(\lambda=1/(2\rho)\) and let \(0<\eta_x\leq1/(2\rho)\). Define
\[
\Delta_k:=\Phi(x^k)-\Gamma(x^k,y^k)=\max_{y\in\mathcal Y}\Gamma(x^k,y)-\Gamma(x^k,y^k), 
\]
and let \(b:=1-2\rho\eta_x\) and \(C_1:=\eta_xb^2+2\rho\eta_x^2\). Then, for \(k=0,\ldots,K\),
\begin{align}
\mathbb EF_\lambda(x^{k+1})
&\le\mathbb EF_\lambda(x^k)
+2\rho\eta_x\mathbb E\Delta_k
-\frac{\eta_x}{4}\mathbb E\|\nabla F_\lambda(x^k)\|^2 \nonumber\\
&\quad+C_1C_g^2L_s^2\mathbb E\|u^{k+1}-g(x^k)\|^2
+8\rho\eta_x^2\ell_f^2\ell_g^2
+\frac{\rho\eta_x^2C_g^2C_f^2}{M}.
\label{eq:variance-sensitive-descent}
\end{align}
\end{lemma}

\begin{proof}
Let \(p(x):=\operatorname{prox}_{\lambda F}(x)\) and define
\[
\mathcal S(x):=\partial\Phi(p(x))\cap
\bigl[\lambda^{-1}(x-p(x))-\partial\nu(p(x))\bigr].
\]
Proximal optimality and the sum rule in Section~\ref{subsec:Aloassum} give \(\mathcal S(x)\ne\varnothing\) for all \(x\in\mathbb R^n\). Since \(p\) is continuous and both subdifferentials have closed graphs, \(\mathcal S\) has a closed graph. Its values lie in the closed ball of radius \(\ell_f\ell_g\) by Remark~\ref{rem:Danskin-Phi}.

For any such multifunction into a compact metric space, the inputs whose values meet a fixed closed set form a closed set. From successive finite closed covers of mesh at most \(2^{-j}\), choose the first set whose intersection with all previous choices meets the value. The choices are Borel measurable, and the nested intersections shrink to a Borel selection. Thus we can choose \(s(x)\in\mathcal S(x)\) so that \(s^k:=s(x^k)\) is \(\mathcal F_k\)-measurable and \(\|s^k\|\leq\ell_f\ell_g\).

Let \(d^k:=\hat x^k-x^k\) and define
\[
\begin{aligned}
\bar v^k&:=\nabla_x\phi(x^k,y^k),&
v_u^k&:=\mathbb E[\tilde v^k\mid\mathcal H_k],\\
\delta^k&:=v_u^k-\bar v^k,&
\epsilon_v^k&:=\tilde v^k-v_u^k.
\end{aligned}
\]
By the conditional independence of the inner and outer samples within each pair,
\[
v_u^k=\nabla g(x^k)^\top\nabla_u f(u^{k+1},y^k).
\]
Jensen's inequality and Assumption~\ref{assum:boundgrad} give \(\|\nabla g(x^k)\|\leq C_g\). Hence, by Assumption~\ref{assum:subgradLsmooth},
\[
\|\delta^k\|^2\leq C_g^2L_s^2\|u^{k+1}-g(x^k)\|^2.
\]
Moreover, \(\mathbb E[\epsilon_v^k\mid\mathcal H_k]=0\). Using the notation \(Z_i^k\) from the proof of Lemma~\ref{lem:xkgapbound} and the conditional independence across the \(M\) pairs, we obtain
\[
\begin{aligned}
\mathbb E[\|\epsilon_v^k\|^2\mid\mathcal H_k]
&=\frac1M\bigl(\mathbb E[\|Z_1^k\|^2\mid\mathcal H_k]-\|v_u^k\|^2\bigr)
\leq\frac{C_g^2C_f^2}{M}.
\end{aligned}
\]

Applying \eqref{eq:xk1-hatk-bound-lambda} and taking conditional expectations gives
\[
\mathbb E[\|\hat x^k-x^{k+1}\|^2\mid\mathcal H_k]
\leq\|bd^k+\eta_x(v_u^k-s^k)\|^2
+\frac{\eta_x^2C_g^2C_f^2}{M},
\]
where the cross term vanishes since \(d^k\), \(v_u^k\), and \(s^k\) are \(\mathcal H_k\)-measurable and \(\epsilon_v^k\) has zero conditional mean. By the weak convexity of \(\phi(\cdot,y^k)\) and \(\Phi\), together with \(s^k\in\partial\Phi(\hat x^k)\), we have
\[
\begin{aligned}
\langle\bar v^k-s^k,d^k\rangle
&\leq\Gamma(\hat x^k,y^k)-\Gamma(x^k,y^k)
+\Phi(x^k)-\Phi(\hat x^k)+\rho\|d^k\|^2\\
&\leq\Delta_k+\rho\|d^k\|^2,
\end{aligned}
\]
where the last inequality follows from \(\Gamma(\hat x^k,y^k)\leq\Phi(\hat x^k)\).
Applying Young's inequality to the bias term gives
\[
2\eta_xb\langle\delta^k,d^k\rangle
\leq\rho\eta_x\|d^k\|^2+\frac{\eta_xb^2}{\rho}\|\delta^k\|^2.
\]
Since \(\|\bar v^k\|,\|s^k\|\leq\ell_f\ell_g\), we also have
\(
\|\bar v^k-s^k+\delta^k\|^2
\leq8\ell_f^2\ell_g^2+2\|\delta^k\|^2.
\)
Expanding the squared norm and using \(b^2+2\rho\eta_xb=b\) and \(b\Delta_k\leq\Delta_k\), we obtain
\[
\begin{aligned}
&\mathbb E[\|\hat x^k-x^{k+1}\|^2\mid\mathcal H_k]\\
&\leq(1-\rho\eta_x)\|d^k\|^2+2\eta_x\Delta_k
+\left(\frac{\eta_xb^2}{\rho}+2\eta_x^2\right)\|\delta^k\|^2
+8\eta_x^2\ell_f^2\ell_g^2+\frac{\eta_x^2C_g^2C_f^2}{M}.
\end{aligned}
\]
Finally, by the definition of the Moreau envelope,
\[
F_\lambda(x^{k+1})\leq F(\hat x^k)+\rho\|\hat x^k-x^{k+1}\|^2,
\qquad
F_\lambda(x^k)=F(\hat x^k)+\rho\|d^k\|^2.
\]
Since \(\nabla F_\lambda(x^k)=-2\rho d^k\), the resulting descent term is
\(
-\rho^2\eta_x\|d^k\|^2=-\frac{\eta_x}{4}\|\nabla F_\lambda(x^k)\|^2.
\)

The envelope is integrable because \(F^*\leq F_\lambda(x^k)\leq F(x^0)+\rho\|x^k-x^0\|^2\) and Lemma~\ref{lem:xkgapbound} ensures that \(x^k\) has a finite second moment. The integrability argument for \(\Delta_k\) preceding Lemma~\ref{lem:deltabound} extends to any \(\eta_y>0\). Indeed, the term discarded there under the step size restriction satisfies
\[
\left(\frac{L_f}{2}-\frac{1}{4\eta_y}\right)\|y^{j+1}-y^j\|^2
\leq\frac{L_fD_y^2}{2}
\]
at every iteration \(j\). Adding this finite constant to the upper bound on \(r(y^{j+1})\) preserves integrability. Substituting the bound on \(\|\delta^k\|^2\) and taking expectations proves \eqref{eq:variance-sensitive-descent}.
\end{proof}
In \eqref{eq:variance-sensitive-descent}, the centered primal sampling noise contributes \(\mathcal O(\eta_x^2/M)\) per iteration, while the bias induced by the tracked inner value is controlled by the mean-square tracking error \(\mathbb E\|u^{k+1}-g(x^k)\|^2\). The effect of the dual sampling variance is analyzed separately in Lemma~\ref{lem:yascent}.

\subsection{Dual ascent and the maximization gap}
Conditional on \(\mathcal H_k\), the dual direction \(\tilde w^k\) is an unbiased estimator of \(\nabla_y f(u^{k+1},y^k)\). To control the maximization gap at \(x^k\), we compare the function values of \(f(u^{k+1},\cdot)\) and \(f(g(x^k),\cdot)\). This comparison requires Lipschitz continuity of \(f\) in \(u\) and avoids imposing Lipschitz continuity of \(\nabla_y f\) in \(u\).

\begin{lemma}\label{lem:yascent}
Let Assumptions~\ref{assum:flip}, \ref{assum:unbias}, and \ref{assum:boundvar} hold, and let \(0<\eta_y\leq1/(2L_f)\). Then, for every \(k=0,\ldots,K\) and any \(\mathcal H_k\)-measurable comparison point \(y\in C\) for which the expectations below exist, the iterates generated by Algorithm~\ref{alg:CSCPG} satisfy
\begin{equation}\label{eq:yascent}
\begin{aligned}
&\mathbb E[\mathcal L(x^k,y)-\mathcal L(x^k,y^{k+1})]\\
&\leq\frac{1}{2\eta_y}\mathbb E\left[\|y-y^k\|^2-\|y-y^{k+1}\|^2\right]
+\frac{\eta_y\sigma_y^2}{N}+2\ell_f\mathbb E\|u^{k+1}-g(x^k)\|.
\end{aligned}
\end{equation}
\end{lemma}

\begin{proof}
For brevity, let \(u:=u^{k+1}\), \(y^+:=y^{k+1}\), \(d:=y^+-y^k\), and \(e:=\tilde w^k-\nabla_y f(u,y^k)\). Define \(h(z):=f(u,z)-r(z)\) for \(z\in C\). By the concavity and \(L_f\)-smoothness of \(f(u,\cdot)\),
\[
f(u,y)-f(u,y^+)
\leq\langle\nabla_y f(u,y^k),y-y^+\rangle+\frac{L_f}{2}\|d\|^2.
\]
Let \(R:=r+\iota_{\mathcal Y}\). The optimality condition for the dual update \eqref{eq:yproxgrad} gives \(\tilde w^k-d/\eta_y\in\partial R(y^+)\). Hence, by the subgradient inequality,
\[
\langle\tilde w^k,y-y^+\rangle+r(y^+)-r(y)
\leq\frac{\|y-y^k\|^2-\|y-y^+\|^2-\|d\|^2}{2\eta_y}.
\]
Combining the preceding inequalities and using
\(
-\langle e,y-y^+\rangle=-\langle e,y-y^k\rangle+\langle e,d\rangle,
\)
together with Young's inequality \(\langle e,d\rangle\leq\eta_y\|e\|^2+\|d\|^2/(4\eta_y)\), we obtain
\[
h(y)-h(y^+)
\leq\frac{\|y-y^k\|^2-\|y-y^+\|^2}{2\eta_y}-\left(\frac{1}{4\eta_y}-\frac{L_f}{2}\right)\|d\|^2
-\langle e,y-y^k\rangle+\eta_y\|e\|^2.
\]
Since \(\eta_y\leq1/(2L_f)\), the term involving \(\|d\|^2\) is nonpositive. By Assumptions~\ref{assum:unbias} and \ref{assum:boundvar} and the \(\mathcal H_k\)-measurability of \(y\) and \(y^k\),
\[
\mathbb E[\langle e,y-y^k\rangle\mid\mathcal H_k]=0,\qquad
\mathbb E[\|e\|^2\mid\mathcal H_k]\leq\frac{\sigma_y^2}{N}.
\]
Moreover, Assumption~\ref{assum:flip} gives
\[
|\Gamma(x^k,z)-h(z)|\leq\ell_f\|u-g(x^k)\|,\qquad z\in C.
\]
Applying this bound at \(y\) and \(y^+\) yields
\[
\mathcal L(x^k,y)-\mathcal L(x^k,y^+)
\leq h(y)-h(y^+)+2\ell_f\|u-g(x^k)\|.
\]
Taking expectations proves \eqref{eq:yascent}.
\end{proof}

Under the assumptions of Lemma~\ref{lem:deltabound} below, Lemmas~\ref{lem:uerrorbound} and \ref{lem:xkgapbound}, together with the Lipschitz continuity of \(g\), ensure that \(x^i\) and \(u^{i+1}\) have finite second moments at every iteration. Moreover,
\[
|f(u,y)|\leq\max_{v\in\mathcal Y}|f(0,v)|+\ell_f\|u\|,\qquad y\in\mathcal Y,
\]
and \(\nu(x^i)\) is integrable by Assumption~\ref{assum:nulip}. Since the functions \(\Gamma(\cdot,y)\), \(y\in C\), are uniformly \(\ell_f\ell_g\)-Lipschitz continuous, so is \(\Phi\). Thus, for any measurable selection \(y_s^*\in Y(x^s)\), the identity \(r(y_s^*)=f(g(x^s),y_s^*)-\Phi(x^s)\) implies that \(r(y_s^*)\) is integrable.

Taking a fixed \(y_0\in C\) in the pathwise estimate in the proof of Lemma~\ref{lem:yascent} gives
\[
r(y^+)
\leq r(y_0)+f(u,y^+)-f(u,y_0)
+\frac{D_y^2}{2\eta_y}+D_y\|e\|+\eta_y\|e\|^2.
\]
The right-hand side is integrable, and \(r\) is bounded below on \(\mathcal Y\) by lower semicontinuity and compactness. Hence, \(r(y^+)\) and the maximization gap \(\Delta_k\) are integrable. This argument requires only a second-moment bound on the centered dual sampling error.

We next use the one-step ascent estimate to control \(\mathbb E\Delta_k\) defined in Lemma~\ref{lem:variance-sensitive}. Comparing the dual iterates with a maximizer at an earlier primal iterate allows the distance terms to telescope over a block of consecutive iterations.

\begin{lemma}\label{lem:deltabound}
Let Assumptions~\ref{assum:gmeansqlip}--\ref{assum:flip} and \ref{assum:nulip}--\ref{assum:boundgrad} hold, and let \(0<\eta_y\leq1/(2L_f)\). For any integers \(1\leq k\leq K\) and \(0\leq s\leq k-1\), let \(y_s^*\in Y(x^s)\) be an \(\mathcal F_s\)-measurable selection. Then the iterates generated by Algorithm~\ref{alg:CSCPG} satisfy
\begin{equation}\label{eq:deltabound}
\begin{aligned}
\mathbb E\Delta_k
&\leq 2\ell_f\ell_g\eta_x(C_gC_f+L_\nu)(k-s)
+\frac{1}{2\eta_y}\mathbb E\left[\|y_s^*-y^{k-1}\|^2-\|y_s^*-y^k\|^2\right]\\
&\quad+\frac{\eta_y\sigma_y^2}{N}+2\ell_f\mathbb E\|u^k-g(x^{k-1})\|.
\end{aligned}
\end{equation}
\end{lemma}

\begin{proof}
Fix \(k\) and \(s\) as in the statement. By the uniform \(\ell_f\ell_g\)-Lipschitz continuity of \(\Gamma(\cdot,y)\) for \(y\in C\) and of \(\Phi\),
\[
\begin{aligned}
\Delta_k
&=\Phi(x^k)-\Gamma(x^k,y^k)\\
&\leq\Phi(x^{k-1})-\Gamma(x^{k-1},y^k)+2\ell_f\ell_g\|x^k-x^{k-1}\|.
\end{aligned}
\]
Since \(y_s^*\in Y(x^s)\), we have \(\Phi(x^s)=\Gamma(x^s,y_s^*)\). Hence,
\[
\begin{aligned}
\Phi(x^{k-1})-\Gamma(x^{k-1},y_s^*)
&=\Phi(x^{k-1})-\Phi(x^s)+\Gamma(x^s,y_s^*)-\Gamma(x^{k-1},y_s^*)\\
&\leq2\ell_f\ell_g\|x^{k-1}-x^s\|.
\end{aligned}
\]
Combining these inequalities and using the triangle inequality yields
\[
\Delta_k
\leq\mathcal L(x^{k-1},y_s^*)-\mathcal L(x^{k-1},y^k)
+2\ell_f\ell_g\sum_{j=s}^{k-1}\|x^{j+1}-x^j\|.
\]
The estimates in the proof of Lemma~\ref{lem:xkgapbound} give
\[
\mathbb E\|x^{j+1}-x^j\|
\leq\eta_x\bigl(\mathbb E\|\tilde v^j\|+L_\nu\bigr)
\leq\eta_x(C_gC_f+L_\nu).
\]
Taking expectations, we obtain
\[
\mathbb E\Delta_k
\leq\mathbb E[\mathcal L(x^{k-1},y_s^*)-\mathcal L(x^{k-1},y^k)]
+2\ell_f\ell_g\eta_x(C_gC_f+L_\nu)(k-s).
\]
Since \(s\leq k-1\), the \(\mathcal F_s\)-measurable selection \(y_s^*\) is also \(\mathcal H_{k-1}\)-measurable. Applying Lemma~\ref{lem:yascent} at iteration \(k-1\) with \(y=y_s^*\) proves \eqref{eq:deltabound}.
\end{proof}

\subsection{Averaged errors and the unified bound}
The primal descent estimate in Lemma~\ref{lem:variance-sensitive} involves the mean-square tracking error, whereas the maximization gap estimate in Lemma~\ref{lem:deltabound} involves the expected norm of the tracking error. We first derive bounds on the corresponding averages and then combine them to establish the stationarity guarantee.

\begin{lemma}[Average tracking error]
\label{lem:average-tracking}
Let the assumptions of Lemmas~\ref{lem:uerrorbound} and \ref{lem:xkgapbound} hold, and let \(\beta_k\equiv\beta\in(0,1]\). For \(k=1,\ldots,K+1\), define
\(
E_k:=\mathbb E\|u^k-g(x^{k-1})\|^2,
\)
and set
\begin{equation}\label{eq:average-tracking-definitions}
\begin{aligned}
q_\beta&:=2\beta-\beta^2,\\
D_B&:=\frac{4(1-\beta)^2\ell_g^2\eta_x^2(C_g^2C_f^2+L_\nu^2)+2\beta^2\sigma_g^2}{B},\\
T_K&:=\frac{E_1}{Kq_\beta}+\frac{D_B}{q_\beta}.
\end{aligned}
\end{equation}
Then
\begin{equation}\label{eq:average-tracking-bounds}
\begin{aligned}
\frac1K\sum_{k=1}^K E_k&\leq T_K,\qquad \frac1K\sum_{k=1}^K E_{k+1}\leq T_K,\\
\frac1K\sum_{k=1}^K\sqrt{E_k}
&\leq H_K:=\min\left\{\sqrt{T_K},\,
\frac{\sqrt{E_1}}{K\beta}+\sqrt{\frac{D_B}{q_\beta}}\right\}.
\end{aligned}
\end{equation}
\end{lemma}
\begin{proof}
Combining Lemmas~\ref{lem:uerrorbound} and \ref{lem:xkgapbound} gives
\[
E_{k+1}\leq(1-\beta)^2E_k+D_B,\qquad k=1,\ldots,K.
\]
Since \(q_\beta=1-(1-\beta)^2\), summing the recursion yields
\[
q_\beta\sum_{k=1}^KE_k\leq E_1-E_{K+1}+KD_B\leq E_1+KD_B.
\]
Thus, \(K^{-1}\sum_{k=1}^K E_k\leq T_K\). Moreover,
\[
\frac1K\sum_{k=1}^KE_{k+1}
\leq(1-\beta)^2T_K+D_B
=T_K-\frac{E_1}{K}\leq T_K.
\]

By Jensen's inequality,
\[
\frac1K\sum_{k=1}^K\sqrt{E_k}
\leq\sqrt{\frac1K\sum_{k=1}^KE_k}
\leq\sqrt{T_K}.
\]
To estimate the contribution of the initial error separately, let \(a:=1-\beta\). Iterating the recursion gives, for \(k=2,\ldots,K+1\),
\[
E_k
\leq a^{2(k-1)}E_1+D_B\sum_{i=0}^{k-2}a^{2i}
=a^{2(k-1)}E_1+\frac{1-a^{2(k-1)}}{q_\beta}D_B.
\]
Taking square roots and summing the resulting geometric bound, including the initial term \(\sqrt{E_1}\), yields
\[
\frac1K\sum_{k=1}^K\sqrt{E_k}
\leq\frac{1-a^K}{K\beta}\sqrt{E_1}+\sqrt{\frac{D_B}{q_\beta}}
\leq\frac{\sqrt{E_1}}{K\beta}+\sqrt{\frac{D_B}{q_\beta}}.
\]
Combining the two estimates proves \eqref{eq:average-tracking-bounds}.
\end{proof}

\begin{theorem}[Stationarity of the regularized primal objective]
\label{theo:constant-batch-bound}
Let Assumptions~\ref{assum:gmeansqlip}--\ref{assum:boundgrad} hold, and suppose that \(D_y>0\). Let \(\rho>0\) be a common weak convexity bound for \(\phi(\cdot,y)\), \(y\in\mathcal Y\), such as \(\rho_0\) in \eqref{eq:general-curvature}. Run Algorithm~\ref{alg:CSCPG} with fixed initial points \(x^0\in\operatorname{dom}\nu\) and \(y^0\in C\), constant tracking weight \(\beta_k\equiv\beta\in(0,1]\), and positive integer batch sizes \(B,M,N,B_{\rm init}\).

Let \(\lambda=1/(2\rho)\), \(0<\eta_x\leq1/(2\rho)\), and \(0<\eta_y\leq1/(2L_f)\). Set
\[
A_0:=\ell_f\ell_g(C_gC_f+L_\nu),\qquad
S:=\left\lceil\frac{D_y}{\sqrt{A_0\eta_x\eta_y}}\right\rceil.
\]
Suppose that \(K\) is a positive multiple of \(S\). Let \(T_K\) and \(H_K\) be defined as in Lemma~\ref{lem:average-tracking}, and set
\(
\Delta_\lambda:=\mathbb EF_\lambda(x^1)-F^*.
\)
Then
\begin{equation}\label{eq:constant-batch-main-bound}
\begin{aligned}
\frac1K\sum_{k=1}^K\mathbb E\|\nabla F_\lambda(x^k)\|^2
&\leq\frac{4\Delta_\lambda}{K\eta_x}
+\Big(16\rho A_0+32\rho\ell_f^2\ell_g^2+\frac{4\rho C_g^2C_f^2}{M}\Big)\eta_x\\
&\quad+12\rho D_y\sqrt{\frac{A_0\eta_x}{\eta_y}}
+\frac{8\rho\eta_y\sigma_y^2}{N}
+8C_g^2L_s^2T_K+16\rho\ell_f H_K.
\end{aligned}
\end{equation}
Furthermore, \(E_1\) and \(\Delta_\lambda\) admit uniform upper bounds independent of \(K\), \(\beta\), and the target accuracy over all admissible step sizes.
\end{theorem}

\begin{proof}
By Lemma~\ref{lem:Phiweakconvexlip}, \(Y(x)\) is nonempty and compact for every \(x\in\mathbb R^n\). The uniform Lipschitz continuity of \(\phi(\cdot,y)\) and the continuity of \(\phi(x,\cdot)\) imply that \(\phi\) is jointly continuous. Thus, \(\Gamma\) is upper semicontinuous, and the continuity of \(\Phi\) implies that \(Y\) has a closed graph. The measurable selection argument in the proof of Lemma~\ref{lem:variance-sensitive} therefore yields a Borel measurable maximizer \(y^*(x)\in Y(x)\).

Partition \(\{1,\ldots,K\}\) into \(K/S\) consecutive blocks of length \(S\). For each \(j=0,\ldots,K/S-1\), set \(s=jS\) and use the same comparison point \(y_s^*:=y^*(x^s)\) throughout the block \(\{s+1,\ldots,s+S\}\). Since \(y_s^*\) is \(\mathcal F_s\)-measurable, Lemma~\ref{lem:deltabound} applies to every iteration in this block.

Summing \eqref{eq:deltabound} over \(k=s+1,\ldots,s+S\), the primal displacement terms contribute
\(
2A_0\eta_x\sum_{i=1}^Si=A_0\eta_xS(S+1),
\)
while the squared distance terms telescope to
\(
\|y_s^*-y^s\|^2-\|y_s^*-y^{s+S}\|^2\leq D_y^2.
\)
Summing over all \(K/S\) blocks, dividing by \(K\), and using \(\mathbb E\|u^k-g(x^{k-1})\|\leq\sqrt{E_k}\), we obtain
\begin{equation}\label{eq:constant-batch-dual-average}
\frac1K\sum_{k=1}^K\mathbb E\Delta_k
\leq A_0\eta_x(S+1)+\frac{D_y^2}{2\eta_yS}
+\frac{\eta_y\sigma_y^2}{N}
+\frac{2\ell_f}{K}\sum_{k=1}^K\sqrt{E_k}.
\end{equation}

Next, summing \eqref{eq:variance-sensitive-descent} over \(k=1,\ldots,K\) and using \(\mathbb EF_\lambda(x^{K+1})\geq F^*\) gives
\[
\begin{aligned}
&\frac1K\sum_{k=1}^K\mathbb E\|\nabla F_\lambda(x^k)\|^2\\
&\leq\frac{4\Delta_\lambda}{K\eta_x}
+\frac{8\rho}{K}\sum_{k=1}^K\mathbb E\Delta_k
+\frac{4C_1C_g^2L_s^2}{K\eta_x}\sum_{k=1}^KE_{k+1}
+32\rho\eta_x\ell_f^2\ell_g^2
+\frac{4\rho\eta_xC_g^2C_f^2}{M}.
\end{aligned}
\]
Since \(0\leq b<1\) and \(2\rho\eta_x\leq1\), we have \(C_1=\eta_x(b^2+2\rho\eta_x)\leq2\eta_x\). By Lemma~\ref{lem:average-tracking}, the averages of \(E_{k+1}\) and \(\sqrt{E_k}\) are bounded by \(T_K\) and \(H_K\), respectively. Moreover, the definition of \(S\) gives
\[
\frac{D_y}{\sqrt{A_0\eta_x\eta_y}}
\leq S\leq\frac{D_y}{\sqrt{A_0\eta_x\eta_y}}+1,
\]
and hence
\[
8\rho A_0\eta_x(S+1)+\frac{4\rho D_y^2}{\eta_yS}
\leq12\rho D_y\sqrt{\frac{A_0\eta_x}{\eta_y}}+16\rho A_0\eta_x.
\]
Combining these estimates with \eqref{eq:constant-batch-dual-average} proves \eqref{eq:constant-batch-main-bound}.

It remains to bound the initialization terms. Since \(x^{-1}=x^0\), the tracking update \eqref{eq:ugtrack} gives
\(
u^1=(1-\beta)u^0+\beta g_{\mathcal B_0}(x^0).
\)
The two sample averages are independent and unbiased at \(x^0\). Hence, with \(v_0:=\mathbb E_\xi\|g(x^0;\xi)-g(x^0)\|^2\),
\[
E_1=v_0\left(\frac{(1-\beta)^2}{B_{\rm init}}+\frac{\beta^2}{B}\right)
\leq\sigma_g^2,
\]
where the inequality follows from \(B_{\rm init},B\geq1\) and \((1-\beta)^2+\beta^2\leq1\).

Finally, taking \(x^0\) as a trial point in the definition of \(F_\lambda(x^1)\) and applying Lemma~\ref{lem:xkgapbound}, we obtain
\[
\begin{aligned}
\Delta_\lambda
&\leq F(x^0)-F^*+\rho\mathbb E\|x^1-x^0\|^2\\
&\leq F(x^0)-F^*+2\rho\eta_x^2(C_g^2C_f^2+L_\nu^2)\\
&\leq F(x^0)-F^*+\frac{C_g^2C_f^2+L_\nu^2}{2\rho}.
\end{aligned}
\]
Both bounds are uniform in \(K\), \(\beta\), and the admissible step sizes.
\end{proof}

In \eqref{eq:constant-batch-main-bound}, \(T_K\) and \(H_K\) control the tracking errors in the primal descent and maximization gap estimates, respectively. When \(\sigma_y=0\), the parameter choices in Corollary~\ref{cor:dual-noise-interpolation} give \(K=\Theta(\epsilon^{-6})\) and \(\beta=\Theta(\epsilon^4)\). With unit batch sizes and fixed \(v_0>0\), the bound \(\sqrt{T_K}\) is of order \(\epsilon\). Summing the geometric decay of the initial error separately gives \(\sqrt{E_1}/(K\beta)=\mathcal O(\epsilon^2)\), allowing \(H_K=\mathcal O(\epsilon^2)\) with a single initialization sample.

\subsection{Oracle complexity and dual sampling variance}\label{subsec:constant-batch}

We first derive the oracle complexity of CSCPG for fixed batch sizes from Theorem~\ref{theo:constant-batch-bound}. Our main complexity result, Corollary~\ref{cor:dual-noise-interpolation}, then quantifies how the bound depends on the dual sampling variance when all batch sizes are one.

\begin{corollary}[Oracle complexity with fixed batch sizes]
\label{cor:constant-batch-complexity}
Under the assumptions of Theorem~\ref{theo:constant-batch-bound}, fix positive integer batch sizes \(B,M,N,B_{\rm init}\) independently of \(\epsilon\). There exist positive constants \(c_\beta,c_x,c_y,C_K\), depending only on the fixed problem data and batch sizes, such that, for \(0<\epsilon\leq1\), the choices
\[
\beta=c_\beta\epsilon^4,\qquad
\eta_x=c_x\epsilon^6,\qquad
\eta_y=c_y\epsilon^2,\qquad
K=S\left\lceil\frac{C_K\epsilon^{-8}}S\right\rceil
\]
yield
\(
\mathbb E\|\nabla F_{1/(2\rho)}(x^\tau)\|^2\leq\epsilon^2,
\)
where \(\tau\) is drawn uniformly from \(\{1,\ldots,K\}\) independently of all samples. The total number of component evaluations, including initialization, is \(\mathcal O(\epsilon^{-8})\).
\end{corollary}

\begin{proof}
Take \(c_y=t\), \(c_\beta=t^2\), \(c_x=t^3\) and \(C_K=t^{-4}\), where \(t\in(0,1]\) is sufficiently small to satisfy the step size conditions. Since \(q_\beta\geq\beta\), \(E_1\leq\sigma_g^2\), and \(K\geq t^{-4}\epsilon^{-8}\), we have
\[
\begin{aligned}
T_K
&\leq\frac{\sigma_g^2}{K\beta}
+\frac{4\ell_g^2(C_g^2C_f^2+L_\nu^2)\eta_x^2}{B\beta}
+\frac{2\beta\sigma_g^2}{B}
\leq\left(\sigma_g^2+\frac{4\ell_g^2(C_g^2C_f^2+L_\nu^2)+2\sigma_g^2}{B}\right)t^2\epsilon^4.
\end{aligned}
\]
Hence, \(H_K\leq\sqrt{T_K}=\mathcal O(t\epsilon^2)\). Moreover,
\[
\frac1{K\eta_x}\leq t\epsilon^2,\qquad
\sqrt{\frac{\eta_x}{\eta_y}}=t\epsilon^2,\qquad
\eta_y=t\epsilon^2.
\]
Using the uniform bound on \(\Delta_\lambda\) from Theorem~\ref{theo:constant-batch-bound} and averaging over \(\tau\), we obtain from \eqref{eq:constant-batch-main-bound} that
\(
\mathbb E\|\nabla F_{1/(2\rho)}(x^\tau)\|^2\leq C_0t\epsilon^2,
\)
where \(C_0\) is independent of \(t\) and \(\epsilon\). Choosing \(t\) sufficiently small proves the stationarity guarantee.

For fixed \(t\), \(S=\Theta(\epsilon^{-4})\), so rounding to a multiple of \(S\) preserves \(K=\Theta(\epsilon^{-8})\). Algorithm~\ref{alg:CSCPG} performs \(K+1\) updates and requires at most
\(
B_{\rm init}+(K+1)(2B+2M+N)
\)
component evaluations, together with two proximal evaluations per update. The factor \(2B\) counts each tracking sample at both primal points. The asserted complexity follows.
\end{proof}

\begin{corollary}[Oracle complexity as a function of dual noise]
\label{cor:dual-noise-interpolation}
Under the assumptions of Theorem~\ref{theo:constant-batch-bound}, let \(\sigma_y^2\) be a given upper bound on the dual sampling variance and set \(B=M=N=B_{\rm init}=1\). For fixed remaining problem data, there exist positive constants \(c_y,c_x,c_\beta,C_K\), independent of \(\epsilon\) and \(\sigma_y\), such that, for \(0<\epsilon\leq1\), the choices
\[
\eta_y=\frac{c_y}{1+\sigma_y^2/\epsilon^2},\qquad
\eta_x=c_x\eta_y\epsilon^4,\qquad
\beta=c_\beta\epsilon^4, \qquad
K=S\left\lceil\frac{C_K\epsilon^{-6}}{\eta_y S}\right\rceil
\]
yield
\(
\mathbb E\|\nabla F_{1/(2\rho)}(x^\tau)\|^2\leq\epsilon^2,
\)
where \(x^\tau\) is the output of Algorithm~\ref{alg:CSCPG}. The total number of component evaluations, including initialization, is
\(
\mathcal O(\epsilon^{-6}+\sigma_y^2\epsilon^{-8}).
\)
In particular, the bound is \(\mathcal O(\epsilon^{-8})\) for fixed \(\sigma_y>0\), and \(\mathcal O(\epsilon^{-6})\) when \(\sigma_y=\mathcal O(\epsilon)\), even with stochastic inner values and primal directions.
\end{corollary}

\begin{proof}
Take \(c_y=t\), \(c_\beta=t^2\), \(c_x=t^3\), and \(C_K=t^{-4}\), where \(t\in(0,1]\) will be chosen independently of \(\epsilon\) and \(\sigma_y\). For sufficiently small \(t\), the step size restrictions hold, and
\[
\frac1{K\eta_x}\leq t\epsilon^2,\qquad
\sqrt{\frac{\eta_x}{\eta_y}}=t^{3/2}\epsilon^2,\qquad
\eta_y\sigma_y^2\leq t\epsilon^2.
\]
Moreover, \(1/(K\beta)\leq t^2\eta_y\epsilon^2\leq t^3\epsilon^2\). Since \(B=1\), \(q_\beta\geq\beta\), and \(\eta_y\leq t\), we have
\[
\begin{aligned}
\frac{D_B}{q_\beta}
&\leq4\ell_g^2(C_g^2C_f^2+L_\nu^2)\frac{\eta_x^2}{\beta}+2\beta\sigma_g^2
\leq\Big(4\ell_g^2(C_g^2C_f^2+L_\nu^2)+2\sigma_g^2\Big)t^2\epsilon^4,
\end{aligned}
\]
Using \(E_1\leq\sigma_g^2\) and the second bound for \(H_K\) in Lemma~\ref{lem:average-tracking} to separate the initial error, we obtain
\[
T_K\leq\sigma_g^2t^3\epsilon^2+\Big(4\ell_g^2(C_g^2C_f^2+L_\nu^2)+2\sigma_g^2\Big)t^2\epsilon^4,\;
H_K\leq\left(\sigma_gt^3+\sqrt{4\ell_g^2(C_g^2C_f^2+L_\nu^2)+2\sigma_g^2}\,t\right)\epsilon^2.
\]
Substituting these estimates and the uniform bound on \(\Delta_\lambda\) into \eqref{eq:constant-batch-main-bound} and averaging over \(\tau\) gives
\(
\mathbb E\|\nabla F_{1/(2\rho)}(x^\tau)\|^2\leq C_0t\epsilon^2,
\)
where \(C_0\) is independent of \(t\), \(\epsilon\), and \(\sigma_y\). The stationarity guarantee follows by choosing \(t\) sufficiently small.

For fixed \(t\), the block length satisfies
\(
S\leq1+\frac{D_y}{\sqrt{A_0c_x}\,\eta_y\epsilon^2}.
\)
Rounding increases \(C_K\epsilon^{-6}/\eta_y\) by less than \(S\). Thus, uniformly in \(\sigma_y\),
\[
K=\Theta\left(\frac{\epsilon^{-6}}{\eta_y}\right)
=\Theta(\epsilon^{-6}+\sigma_y^2\epsilon^{-8}).
\]
The total number of component evaluations is at most \(1+5(K+1)\), which proves the claim.
\end{proof}

Table~\ref{tab:theory-regimes} compares sufficient component counts under a common Moreau stationarity criterion. The first two rows concern the unregularized setting with an unconstrained primal domain and the same dual projection. We impose both sets of assumptions, including the two-point sampling condition, and take \(\rho=L\) in \(\lambda=1/(2\rho)\), where \(L\) is the smoothness constant of the coupling in~\cite{deng2025coda}. With matched initialization, step sizes, tracking weights, batch sizes, and sample realizations, including shared outer samples for the two gradients, basic CODA-Primal and CSCPG generate the same iterates on this common problem class.

For fixed positive noise, the parameter choice for basic CODA-Primal in~\cite[Theorem~2]{deng2025coda} uses a constant gradient batch and a tracking batch of order \(\epsilon^{-4}\). Counting two inner-function evaluations per tracking sample over \(\mathcal O(\epsilon^{-8})\) updates gives the inner-value complexity in the first row.
\begin{table}[htbp]
\centering\small
\caption{Component evaluations sufficient for $\mathbb E\|\nabla F_\lambda(x^\tau)\|^2\le\epsilon^2$. Counts include initialization.}
\label{tab:theory-regimes}
\begin{tabular}{@{}lcc@{}}
\toprule
Analysis and regime & Gradients & Inner values\\
\midrule
Basic CODA-Primal, fixed noise
& $\mathcal O(\epsilon^{-8})$ & $\mathcal O(\epsilon^{-12})$\\
CSCPG, fixed batches and fixed noise
& $\mathcal O(\epsilon^{-8})$ & $\mathcal O(\epsilon^{-8})$\\
CSCPG, unit batches and given $\sigma_y^2$
& $\mathcal O(\epsilon^{-6}+\sigma_y^2\epsilon^{-8})$
& $\mathcal O(\epsilon^{-6}+\sigma_y^2\epsilon^{-8})$\\
CSCPG, unit batches and $\sigma_y=\mathcal O(\epsilon)$
& $\mathcal O(\epsilon^{-6})$ & $\mathcal O(\epsilon^{-6})$\\
\bottomrule
\end{tabular}
\end{table}

The difference in tracking batch sizes stems from how the two analyses bound the inner sampling error. Up to fixed factors, the noise terms in~\cite[Appendix~C.2.1]{deng2025coda} and Lemma~\ref{lem:average-tracking} are, respectively,
\[
\frac1\beta\sqrt{\frac{\beta^2\sigma^2}{B}}=\frac{\sigma}{\sqrt B},
\qquad
\sqrt{\frac{\beta^2\sigma_g^2}{Bq_\beta}}
=\frac{\sigma_g}{\sqrt B}\sqrt{\frac{\beta}{2-\beta}},
\]
where \(B\) denotes the tracking batch size in both expressions. In~\cite{deng2025coda}, this batch size is denoted by \(M\), and \(\sigma\) is the noise bound. In our analysis, accumulating the squared sampling errors before taking square roots allows us to reduce the noise contribution by decreasing \(\beta\), provided that the accompanying displacement term of order \(\eta_x/\sqrt{B\beta}\) is controlled. Lemma~\ref{lem:average-tracking} treats the initial tracking error separately by exploiting its geometric decay.

The two terms in the complexity bound of Corollary~\ref{cor:dual-noise-interpolation} are of the same order when \(\sigma_y=\Theta(\epsilon)\). The parameter choices use a supplied variance bound and problem-dependent constants, including an upper bound on the initial objective gap. When \(\sigma_y=0\), the dual gradient is exact at the tracked input \(u^{k+1}\), which may still differ from \(g(x^k)\). If computing an exact dual gradient requires a full finite sum, all component evaluations must be counted. When the inner value, its Jacobian, and both outer partial gradients are evaluated exactly, Corollary~\ref{cor:exact-oracle} in Appendix~\ref{app:exact-oracle} gives an \(\mathcal O(\epsilon^{-6})\) iteration bound even when \(f(\cdot,y)\) is nonconvex.

Only the component of the dual sampling error along feasible dual directions affects the proximal update. This observation yields the following refinement of Corollary~\ref{cor:dual-noise-interpolation}.

\begin{corollary}[Variance along feasible dual directions]
\label{cor:projected-noise}
Let \(U:=\operatorname{span}(C-C)\) and let \(P_U\) denote the orthogonal projection onto \(U\). In Corollary~\ref{cor:dual-noise-interpolation}, replace \eqref{eq:bv-y} by the uniform bound
\[
\mathbb E_\zeta\bigl\|P_U\bigl(\nabla_y f(u,y;\zeta)-\nabla_y f(u,y)\bigr)\bigr\|^2\leq\sigma_{y,U}^2,
\qquad u\in\mathbb R^q,\ y\in C.
\]
Then the same stationarity guarantee holds with \(\sigma_y\) replaced by \(\sigma_{y,U}\) in the parameter choices, and the total component complexity is
\(
\mathcal O(\epsilon^{-6}+\sigma_{y,U}^2\epsilon^{-8}).
\)
\end{corollary}

\begin{proof}
For any \(z,y^k\in C\), we have \(z-y^k\in U\), so
\(
\langle\tilde w^k,z-y^k\rangle=\langle P_U\tilde w^k,z-y^k\rangle.
\)
Thus, projecting the dual direction onto \(U\) leaves the proximal update unchanged. In the proof of Lemma~\ref{lem:yascent}, both \(d\) and \(y-y^k\) belong to \(U\). We may therefore replace \(e\) by \(P_Ue\) in both inner products before applying Young's inequality. Conditional on \(\mathcal H_k\), the projected error has mean zero and second-moment at most \(\sigma_{y,U}^2/N\). The same substitution applies to the integrability estimate for \(r(y^+)\) preceding Lemma~\ref{lem:deltabound}. The result follows from Corollary~\ref{cor:dual-noise-interpolation}.
\end{proof}

On the probability simplex, all feasible displacements have zero coordinate sum. Consequently, adding a common random scalar to all coordinates of the dual gradient leaves the update unchanged. If the entire dual sampling error has this form, we may take \(\sigma_{y,U}=0\), and the complexity reduces to \(\mathcal O(\epsilon^{-6})\).

If \(y^\tau\) is retained at the same randomly selected index, \eqref{eq:constant-batch-dual-average} and the parameter choices in Corollary~\ref{cor:dual-noise-interpolation} also give
\(
\mathbb E[\Phi(x^\tau)-\Gamma(x^\tau,y^\tau)]
=\frac1K\sum_{k=1}^K\mathbb E\Delta_k
=\mathcal O(\epsilon^2).
\)
The same conclusion holds under Corollary~\ref{cor:projected-noise}. This estimate controls the maximization gap and does not, in general, imply joint stationarity of \((x^\tau,y^\tau)\).

\section{Numerical Experiments}\label{sec:numerexp}

We study how dual noise and inner estimation affect stationarity and prediction in a problem with computable population means. We then compare two first-order implementations on imbalanced image classification.

\subsection{Random function learning}

We study the effect of dual noise and tracking correction on the random function learning problem in \eqref{eq:ermf}. We fit the coefficients of a quadratic function to mean responses under three rotation distributions and evaluate its predictions at new inputs and rotation ranges.

Let \(R_\xi\) denote the planar rotation through the angle \(\xi\). For a symmetric matrix \(Q\) and \(x=(q_{11},q_{12},q_{22},b_1,b_2,d)\in[-2,2]^6\), define
\[
G(z,x;\xi)=\tfrac12(R_\xi z)^\top Q(R_\xi z)+b^\top R_\xi z+d,
\qquad
m_h(z;x)=\mathbb E_{\xi\sim U[-h,h]}G(z,x;\xi).
\]
We draw 24 inputs \(z_j\) uniformly from \([-1,1]^2\) and compute the target means analytically for \(h_t\in\{\pi/12,\pi/4,5\pi/12\}\) using \(x_\star=(1.35,0.65,-0.55,-0.65,0.8,0.25)\). Since \(G\) is linear in \(x\), the residuals take the form
\[
g_{j,t}(x)=m_{h_t}(z_j;x)-m_{h_t}(z_j;x_\star)=a_{j,t}^\top(x-x_\star).
\]
We minimize the largest loss over the training inputs by solving
\[
\min_{x\in[-2,2]^6}\max_{y\in\Lambda_{24}}\sum_{j=1}^{24}y_jL_j(g(x)),
\qquad
L_j(u)=\frac13\sum_{t=1}^3\ell(u_{j,t}),
\]
where \(\ell(s)=s^2/[2(1+s^2)]\).
The objective is affine in \(y\). Since \(\ell''(s)\geq-1/4\), a common weak convexity bound is
\[
\rho=\frac14\max_j\lambda_{\max}\left(\frac13\sum_{t=1}^3a_{j,t}a_{j,t}^\top\right)\simeq0.690881.
\]
At the interior initial point, the Hessian of the unique active branch has a minimum eigenvalue \(-0.587\), establishing the nonconvexity of the primal value function. The stacked design matrix has full column rank, so \(x_\star\) is the unique minimizer. For \(x\ne x_\star\), every active loss decreases to first order along \(x_\star-x\).

For each inner sample, we draw one angle independently per environment and share it across all inputs in that environment. Independently, we sample one of the 72 Jacobian rows uniformly and evaluate it at a fresh angle, scaling the result by 72 to obtain an unbiased estimate. To vary the dual noise level, we add independent symmetric random signs scaled by \(\alpha/\sqrt{24}\) to the coordinates of the dual gradient at the tracked input.

All configurations share the same \(x^0\), drawn uniformly from \([-0.3,0.3]^6\), and uniform dual weights \(y_j^0=1/24\). We use five paired runs with \(\eta_x=\eta_y=0.1\), \(B_{\rm init}=64\), \(B=M=16\), \(N=1\), and \(\beta=0.01\). We compare CSCPG at \(\alpha\in\{0,0.02,0.10\}\). At \(\alpha=0.02\), we also replace \eqref{eq:ugtrack} with either the moving average \((1-\beta)u^k+\beta g_{\mathcal B_k}(x^k)\) or the current-batch estimate \(g_{\mathcal B_k}(x^k)\), keeping the other updates unchanged. The main comparison covers the first 5,000 updates.

Let \(F(x)=\max_jL_j(g(x))+\iota_{[-2,2]^6}(x)\). We estimate \(\|\nabla F_\lambda(x^k)\|\) at \(\lambda=1/(2\rho)\) by solving the proximal epigraph problem with SLSQP. We bound the numerical error using a feasible upper bound and a convex combination of quadratic lower bounds for the individual losses. The error bound is below \(1.3\times10^{-4}\) for all 275 norm estimates across the five configurations from initialization through iteration 5,000.

We also record the maximization gap \(\max_jL_j(g(x^k))-\sum_j y_j^k L_j(g(x^k))\) and the squared tracking error \(\|u^k-g(x^{k-1})\|^2\), with \(x^{-1}=x^0\). We compute the root mean squared error (RMSE) between the mean responses of \(x^k\) and \(x_\star\) over 200 new inputs drawn uniformly from \([-1,1]^2\) and 31 equally spaced rotation half-widths in \([\pi/12,5\pi/12]\).

\begin{figure}[htbp]
\centering
\includegraphics[width=.95\linewidth]{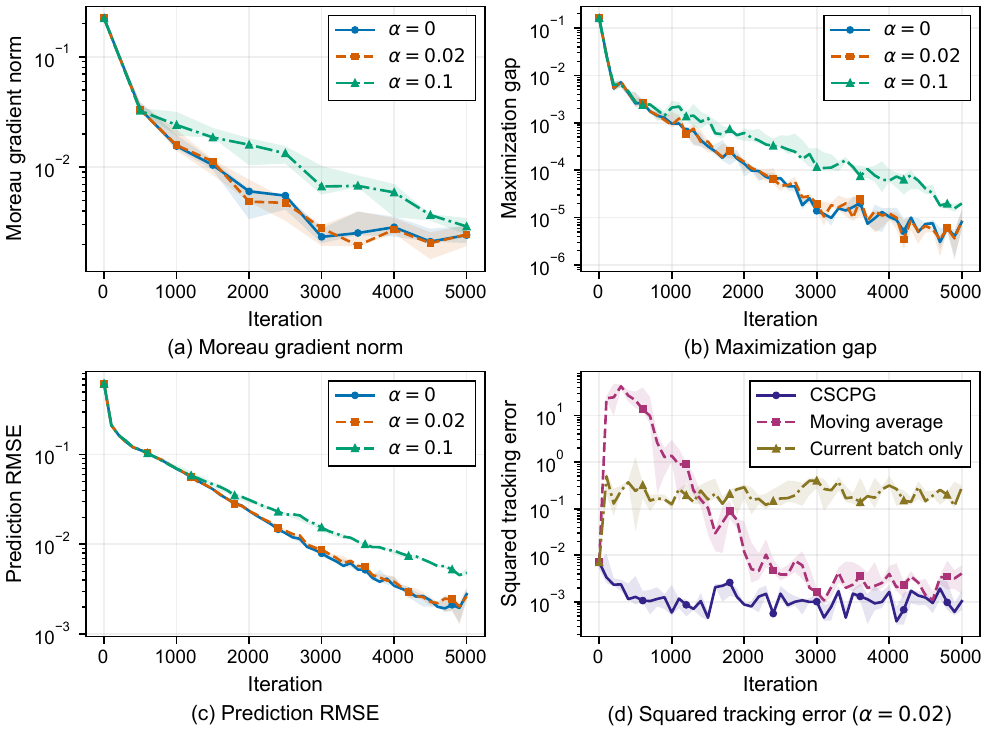}
\caption{Random function learning over five paired runs. Panels (a)--(c) compare three dual noise levels for CSCPG, and panel (d) compares the three trackers at \(\alpha=0.02\). Lines connect medians recorded every 500 updates in (a) and every 100 updates in (b)--(d). Shaded bands indicate interquartile ranges.}
\label{fig:rotation-progress}
\end{figure}

In Fig.~\ref{fig:rotation-progress}(b)--(c), \(\alpha=0.10\) gives the largest median maximization gap and prediction RMSE at every recorded iteration after 2,500. At iteration 5,000, the interquartile ranges of the Moreau gradient norm overlap across the three noise levels, as shown in Table~\ref{tab:rotation-endpoints}.

The dual variance term in \eqref{eq:constant-batch-main-bound} increases with \(\alpha^2\). The bound concerns the average expected squared Moreau gradient norm, whereas Fig.~\ref{fig:rotation-progress}(a) reports median norms at selected iterations. These fixed-parameter experiments do not test the asymptotic complexity rate.

At \(\alpha=0.02\), CSCPG has the lowest median squared tracking error at all 50 recorded iterations after initialization in Fig.~\ref{fig:rotation-progress}(d).

\begin{table}[htbp]
\centering
\caption{Prediction RMSE and Moreau gradient norm at iteration 5,000,
reported as the median [first quartile, third quartile] over five runs.}
\label{tab:rotation-endpoints}
\begin{tabular}{lccc}
\toprule
Inner estimate & $\alpha$ & Prediction RMSE & $\|\nabla F_\lambda(x^k)\|_2$\\
\midrule
CSCPG & 0 & 0.0028 [0.0024, 0.0032] & 0.0024 [0.0020, 0.0029] \\
CSCPG & 0.02 & 0.0026 [0.0024, 0.0033] & 0.0024 [0.0019, 0.0030] \\
CSCPG & 0.10 & 0.0048 [0.0045, 0.0054] & 0.0029 [0.0024, 0.0034] \\
Moving average & 0.02 & 0.0075 [0.0061, 0.0095] & 0.0085 [0.0076, 0.0087] \\
Current batch only & 0.02 & 0.0668 [0.0610, 0.0705] & 0.0470 [0.0390, 0.0477] \\
\bottomrule
\end{tabular}
\end{table}

For the budget comparisons, we extend the runs beyond 5,000 updates. At \(\alpha=0.02\), CSCPG achieves the lowest median prediction RMSE and Moreau gradient norm under a common budget of 255,064 component evaluations, despite evaluating each tracking sample twice. This budget includes initialization and charges the shared outer gradient with respect to \(u\) once per update.

The prediction ranking is sensitive to the cost measure and the choice of checkpoint. We also consider a budget of \(10^7\) units, counting individual entries of the inner vector, sampled Jacobian rows, loss values, derivatives, and random signs separately. Both comparisons exclude diagnostics. CSCPG again has the lowest median Moreau gradient norm. The moving average has the lowest median RMSE at the last checkpoints with both metrics available, but CSCPG ranks first when we use the more frequent RMSE measurements up to the same budget. Thus, more accurate tracking does not consistently translate into better predictions.

\subsection{Deep AUC maximization}\label{subsec:deepaucmax}

We next consider deep AUC maximization for imbalanced binary classification, where the aim is to rank positive examples above negative ones. We examine how the fraction of positive training examples affects CSCPG and compare its predictive performance with a first-order adaptation of SCGDA~\cite{gao2021convergence}.

Let \(\{(\mathbf x_i,y_i)\}_{i=1}^n\) be a training set with \(y_i\in\{0,1\}\) and positive fraction \(p=n^{-1}\sum_{i=1}^n y_i\). Following the compositional AUC formulation~\cite{ying2016stochastic,yuan2021compositional}, we take one gradient step on the mean training cross-entropy \(L_{\rm CE}\) to obtain the adapted network weights
\[
T(\mathbf w)=\mathbf w-\gamma\nabla L_{\rm CE}(\mathbf w),\qquad \gamma=0.01.
\]
Let \(s_i\) denote the sigmoid score of \(\mathbf x_i\) at \(T(\mathbf w)\). With unit margin and weight penalty coefficient \(\lambda_w=10^{-4}\), we consider
\begin{equation}\label{eq:intro_deep_auc}
\min_{\substack{\mathbf w\in[-5,5]^{d_w}\\a,b\in[-1,1]}}
\max_{\theta\in[0,1]}
\left\{\frac1n\sum_{i=1}^n\psi_i+\frac{\lambda_w}{2}\|\mathbf w\|^2\right\},
\end{equation}
where \(d_w\) is the number of network parameters and
\[
\begin{aligned}
 \psi_i={}&(1-p)y_i(s_i-a)^2+p(1-y_i)(s_i-b)^2\\
 &+2\theta[p(1-p)+(p-y_i)s_i]-p(1-p)\theta^2.
\end{aligned}
\]
This model has the compositional structure of \eqref{eq:scmmo1}, with \(x=(\mathbf w,a,b)\), \(g(x)=(T(\mathbf w),a,b)\), and \(y=\theta\). The objective can be nonconvex in \(\mathbf w\) and is \(2p(1-p)\)-strongly concave in \(\theta\).

For CIFAR-10, CIFAR-100~\cite{krizhevsky2009learning}, and STL-10~\cite{coates2011analysis}, we designate the classes in the upper half of the class index range as positive. Dogs form the positive class in CATvsDOG, our local split of Microsoft PetImages~\cite{microsoftpetimages}. The training and validation pools contain 45,000 and 5,000 images for each CIFAR dataset, 4,000 and 1,000 for STL-10, and 19,000 and 1,000 for CATvsDOG, respectively.

We subsample the training pools without replacement at target positive fractions of \(1\%\), \(10\%\), and \(30\%\) for CSCPG and compare both methods at \(10\%\) over three paired runs. Class availability determines the training size, and the loss uses the realized positive fraction. We initially balance the validation sets.

Table~\ref{tab:deep_auc_data_splits} reports the sample sizes for the comparison at \(10\%\) positives. We retain the original runs for CIFAR-10 and STL-10 and use additional runs for CIFAR-100 and CATvsDOG. For the latter two datasets, we exclude validation images matching the selected training set and test images matching the full training and validation pools. We check for exact matches in either the source images or their \(32\times32\) RGB representations before standardization. This excludes 10 test images from CIFAR-100 and nine from CATvsDOG.

\begin{table}[htbp]
\centering
\caption{Sample sizes at a target training positive fraction of \(10\%\). Ranges show variation across three runs. Validation and test counts reflect the images used for evaluation.}
\label{tab:deep_auc_data_splits}
\small
\begin{tabular}{@{}lrrr@{}}
\toprule
Dataset & Training & Validation & Test\\
\midrule
CIFAR-10 & 24,984--24,993 & 4,972--4,988 & 10,000\\
CIFAR-100 & 24,922--24,944 & 4,859--4,898 & 9,990\\
STL-10 & 2,214--2,251 & 948--986 & 8,000\\
CATvsDOG & 10,558--10,565 & 979--993 & 4,989\\
\bottomrule
\end{tabular}
\end{table}

We standardize each input coordinate using statistics from the training subset. Both methods use a CIFAR-style ResNet20 with centered Softplus activations and no batch normalization, data augmentation, or warm-up. We initialize \(a^0=b^0=0.5\), \(\theta^0=1\), and the tracker at \(T(\mathbf w^0)\) computed over the full training set.

Each epoch consists of \(\lceil n/128\rceil\) updates with independent inner and outer batches of 128 examples sampled with replacement. At each epoch, we recompute the adapted weights on the full training set and evaluate AUC using the resulting sigmoid scores. We report test AUC at the prespecified endpoint of 100 epochs.

On a smaller CIFAR-10 split with \(10\%\) positives, we compare constant step sizes in \(\{0.01,0.02,0.05,0.10\}\) over ten epochs. The highest final validation AUC occurs at \(0.10\) for CSCPG and \(0.05\) for SCGDA. We use these initial step sizes across all datasets, with a multiplier \(d_k\) that starts at one and decreases tenfold at epochs 10 and 20.

CSCPG updates the tracker using \eqref{eq:ugtrack} with a shared inner batch and \(\beta=0.1\), then evaluates both directions at the updated tracker. The primal and dual step sizes are \(0.10d_k\). The SCGDA adaptation evaluates both directions at the current tracker and takes a projected primal step of size \(0.05d_k\). With \(r_0=0.1/3\) and \(r_k=r_0d_k\), it moves a fraction \(r_k\) of the way toward the projected dual point computed with step size \(0.05/r_0\). It then updates the tracker with weight \(3r_k\) on the inner estimate at the new primal point.

To avoid Hessian-vector products, both methods approximate the Jacobian of \(T\) by the identity. We add the weight penalty gradient explicitly, clip each coordinate of the primal and dual directions to \([-1,1]\), and enforce the box constraints. The Jacobian approximation and gradient clipping can introduce bias, so the convergence guarantees in Section~\ref{sec:converanaly} do not directly apply to these implementations. We therefore evaluate their predictive performance.

\begin{figure}[htbp]
\centering
\includegraphics[width=.96\linewidth]{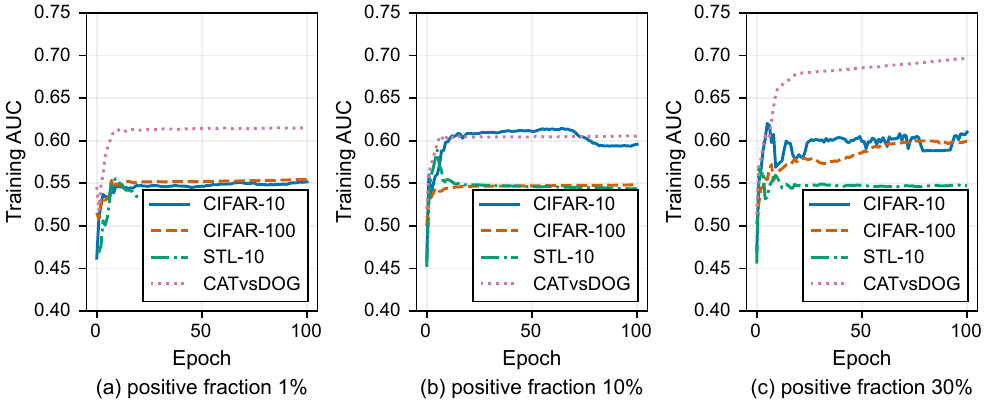}
\caption{Mean training AUC of CSCPG over three runs at each target positive fraction. All three panels use the original training runs.}
\label{fig:deep_auc_train}
\end{figure}

Figure~\ref{fig:deep_auc_train} shows that CSCPG attains its highest mean training AUC at epoch 100 with \(30\%\) positives on all four datasets. On CIFAR-100 and CATvsDOG, however, the final mean training AUC is lower at \(10\%\) than at \(1\%\). Changing the positive fraction also changes the training size, the number of updates per epoch, and the dual curvature, so these curves reflect their combined effects.

\begin{figure}[htbp]
\centering
\includegraphics[width=.86\linewidth]{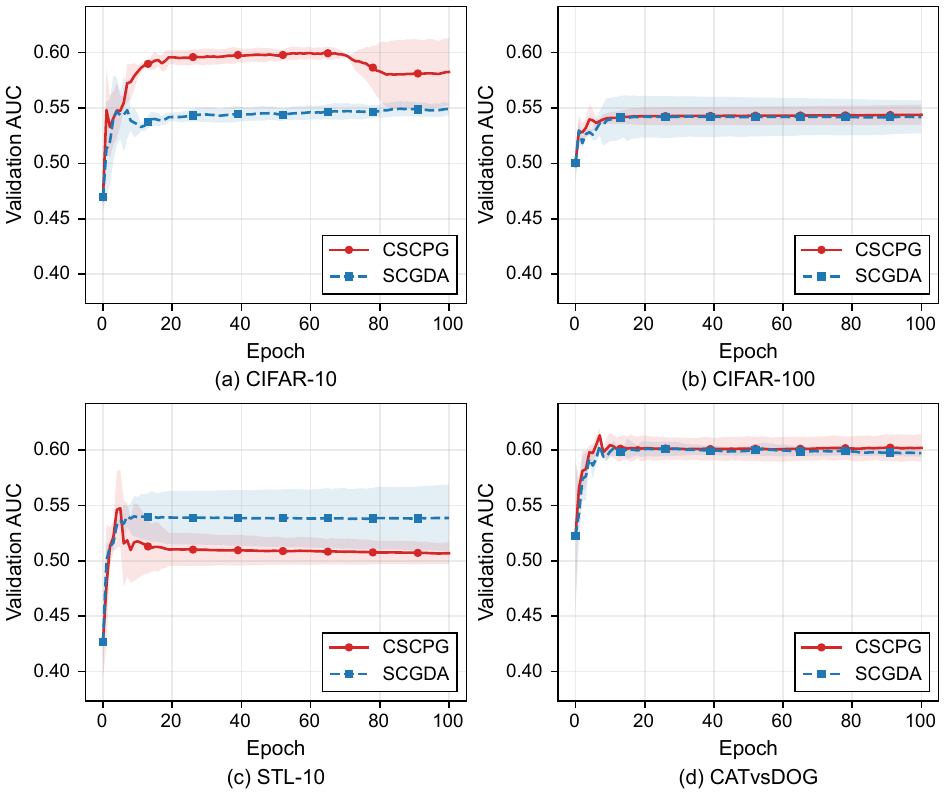}
\caption{Validation AUC of CSCPG and the first-order SCGDA adaptation at a target training positive fraction of \(10\%\). Lines show means over three paired runs. Shaded bands extend one sample standard deviation on either side of the mean.}
\label{fig:deep_auc_validation}
\end{figure}

Figure~\ref{fig:deep_auc_validation} compares the validation trajectories at \(10\%\) positives. On CIFAR-10, CSCPG maintains a higher mean validation AUC for most of training. One run accounts for most of the decline in the later epochs. On STL-10, SCGDA maintains a higher mean validation AUC after the first few epochs. The two methods follow similar trajectories on CIFAR-100 and CATvsDOG.

\begin{table}[htbp]
\centering
\caption{Test AUC at epoch 100 with a target training positive fraction of \(10\%\). Entries are means \(\pm\) sample standard deviations over three paired runs. We subtract the SCGDA AUC from the CSCPG AUC within each run before averaging.}
\label{tab:deep_auc_final}
\small
\begin{tabular}{@{}lccc@{}}
\toprule
Dataset & CSCPG & SCGDA adaptation & Paired difference\\
\midrule
CIFAR-10 & $0.5973\pm0.0419$ & $0.5560\pm0.0104$ & $+0.0414\pm0.0348$\\
CIFAR-100 & $0.5476\pm0.0037$ & $0.5471\pm0.0044$ & $+0.0005\pm0.0080$\\
STL-10 & $0.5241\pm0.0174$ & $0.5610\pm0.0441$ & $-0.0368\pm0.0288$\\
CATvsDOG & $0.6007\pm0.0091$ & $0.5912\pm0.0050$ & $+0.0095\pm0.0046$\\
\bottomrule
\end{tabular}
\end{table}

Table~\ref{tab:deep_auc_final} shows that CSCPG achieves higher test AUC in all three paired runs on CIFAR-10 and CATvsDOG, whereas SCGDA performs better in all three runs on STL-10. On CIFAR-100, the mean difference is small and the paired differences vary in sign. For the same fitted models, excluding exact test matches preserves the ordering of the methods in every pair on CIFAR-100 and CATvsDOG.

CSCPG evaluates the inner map twice per update and SCGDA once. Comparing CSCPG at epoch 50 with SCGDA at epoch 100 matches the number of inner-map evaluations during training, although SCGDA performs twice as many outer updates. This comparison preserves the ordering of the mean validation AUCs observed when both methods train for 100 epochs. The relative advantage of each method thus varies across datasets under both budgets.

\section{Conclusion}\label{sec:conclusion}

We analyzed CSCPG for regularized stochastic compositional minimax problems under general dual concavity. Separating the geometrically decaying initial tracking error from the accumulated sampling noise allows us to control the maximization gap with a single initialization sample. When each tracking sample can be evaluated at two successive iterates, CSCPG achieves the expected squared Moreau gradient norm bound \(\epsilon^2\) in \(\mathcal O(\epsilon^{-6}+\sigma_y^2\epsilon^{-8})\) component evaluations using one sample per batch. In particular, the complexity reduces to \(\mathcal O(\epsilon^{-6})\) when \(\sigma_y=\mathcal O(\epsilon)\), even with stochastic inner values and primal directions. In random function learning, the correction reduced median tracking error without consistently improving prediction accuracy. In deep AUC maximization, the relative performance of the two first-order methods varied across datasets. An open question is whether dual variance reduction can improve the complexity bound at fixed positive dual variance under the same sampling assumptions.

\backmatter

\begin{appendices}
\section{Supporting geometric proofs}\label{app:geometry}
The following arguments justify the structural statements used in the main analysis. The proximal Moreau representation follows the framework
of~\cite{boct2023alternating}.

\subsection{Proof of Lemma~\ref{lem:weakconcompo}}\label{subsec:proof_lem_weakconcompo}
\begin{proof}
Fix $y\in\mathcal Y$. The chain rule gives $\nabla_x\phi(x,y)=\nabla g(x)^\top\nabla_u f(g(x),y)$.
By Remark~\ref{rem:deterministic-g-lip}, $g$ is $\ell_g$-Lipschitz
and $\|\nabla g(x)\|\le\ell_g$. Differentiability and the uniform
$\ell_f$-Lipschitz property give $\|\nabla_u f(u,y)\|\le\ell_f$.
Consequently, for $x,z\in\mathbb R^n$,
\begin{align*}
\|\nabla_x\phi(x,y)-\nabla_x\phi(z,y)\|
&\le \|\nabla g(x)-\nabla g(z)\|\,\|\nabla_u f(g(x),y)\|\\
&\quad+\|\nabla g(z)\|\,\|\nabla_u f(g(x),y)-\nabla_u f(g(z),y)\|\\
&\le(\ell_fL_g+L_s\ell_g^2)\|x-z\|.
\end{align*}
Applying the descent lemma to $-\phi(\cdot,y)$ gives~\eqref{eq:phi-weak-convexity}.
Equivalently, $\phi(\cdot,y)+\frac{\rho_0}{2}\|\cdot\|^2$ satisfies the first-order convexity inequality, so it is convex.
Also,
\[
|\phi(x,y)-\phi(z,y)|\le\ell_f\|g(x)-g(z)\|
\le\ell_f\ell_g\|x-z\|.
\]
For a fixed $x$, the value $g(x)$ is independent of $y$.
Hence, concavity and $L_f$-Lipschitz continuity of the gradient in $y$
follow from Assumption~\ref{assum:flip}. No convexity of the outer
primal function is used.
\end{proof}

\subsection{Proof of Lemma~\ref{lem:Phiweakconvexlip}}\label{subsec:proof_lem_Phiweakconvexlip}
\begin{proof}
For each \(x\in\mathbb R^n\), the function \(\Gamma(x,\cdot)=\phi(x,\cdot)-r\) is upper semicontinuous on the compact set \(\mathcal Y\) and is finite at every point of \(C\). Since \(C\ne\varnothing\) and \(\Gamma(x,\cdot)\) never takes the value \(+\infty\), its maximum is finite and attained. The maximizer set \(Y(x)\) is a closed subset of \(\mathcal Y\) and hence compact.

For each \(y\in C\), Lemma~\ref{lem:weakconcompo}
shows that \(\phi(\cdot,y)\) is \(\rho_0\)-weakly convex on \(\mathbb R^n\), with \(\rho_0\) independent of \(y\). Since \(r(y)\) is a finite constant independent of \(x\), \(\Gamma(\cdot,y)+\frac{\rho_0}{2}\|\cdot\|^2\) is convex. Taking the pointwise maximum over \(C\),
\[
\Phi(\cdot)+\frac{\rho_0}{2}\|\cdot\|^2
=\max_{y\in C}\Big\{\Gamma(\cdot,y)+\frac{\rho_0}{2}\|\cdot\|^2\Big\}
\]
is a convex function on \(\mathbb R^n\). Hence, \(\Phi\) is \(\rho_0\)-weakly convex.

To prove \eqref{eq:Phi-weak-convexity}, let \(x_1,x_2\in\mathbb R^n\), \(y_2\in Y(x_2)\), and \(v =\nabla_x\phi(x_2,y_2)\). By the definition of \(\Phi\), we have $\Phi(x_1) \geq \phi(x_1,y_2)-r(y_2)$. By Lemma~\ref{lem:weakconcompo},
\[
\begin{aligned}
\Phi(x_1)
&\geq \phi(x_2,y_2)-r(y_2) + \langle v,x_1-x_2\rangle - \frac{\rho_0}{2}\|x_1-x_2\|^2 \\
&= \Phi(x_2) + \langle v,x_1-x_2\rangle - \frac{\rho_0}{2}\|x_1-x_2\|^2.
\end{aligned}
\]

It remains to prove the Lipschitz continuity of \(\Phi\). Let \(x_1,x_2\in\mathbb R^n\) and \(y_1\in Y(x_1)\). Then
\(y_1\in C\), and thus \(r(y_1)\) is finite. Moreover, \(y_1\) is also feasible
for the maximization at \(x_2\), which implies that \(\Phi(x_2)\geq\phi(x_2,y_1)-r(y_1)\). Hence
\[
\begin{aligned} \Phi(x_1)-\Phi(x_2) &= \phi(x_1,y_1)-r(y_1)-\Phi(x_2) \\ &\leq \phi(x_1,y_1)-r(y_1) - \big(\phi(x_2,y_1)-r(y_1)\big) \\
&= \phi(x_1,y_1)-\phi(x_2,y_1) \\
&\leq \ell_f\ell_g\|x_1-x_2\|, \end{aligned}
\]
by Lemma~\ref{lem:weakconcompo}. Exchanging \(x_1\) and \(x_2\) gives the reverse inequality, which proves \eqref{eq:Phi-Lipschitz}.
Finally, since \(\Phi\) is finite and continuous on \(\mathbb R^n\) and \(\nu\) is proper and lower semicontinuous, \(F=\Phi+\nu\) is proper and lower semicontinuous, with \(\operatorname{dom}F=\operatorname{dom}\nu\). Moreover, the convexity of \(\nu\) implies that
\[
F+\frac{\rho_0}{2}\|\cdot\|^2
=\left(\Phi+\frac{\rho_0}{2}\|\cdot\|^2\right)+\nu
\]
is convex. Hence, \(F\) is \(\rho_0\)-weakly convex.
\end{proof}

\subsection{Proof of Lemma~\ref{lem:moreausmooth}}\label{subsec:proof_lem_moreausmooth}
\begin{proof}
Fix \(\lambda>0\) with \(\lambda\rho<1\), and let \(x\in\mathbb R^n\). The function
\(
\bar F(z):=F(z)+\frac{1}{2\lambda}\|z-x\|^2
\)
is proper, lower semicontinuous, and \((\lambda^{-1}-\rho)\)-strongly convex. Indeed, it is the sum of the convex function \(F+\frac{\rho}{2}\|\cdot\|^2\) and a quadratic with Hessian \((\lambda^{-1}-\rho)I\). Thus \(\bar F\) has a unique minimizer \(\operatorname{prox}_{\lambda F}(x)\), and \(F_\lambda(x)\) is finite.

Let \(H:=F+\frac{\rho}{2}\|\cdot\|^2\), \(a:=1-\lambda\rho\), and \(\mu:=\lambda/a\). Completing the square gives
\[
F_\lambda(x)=H_\mu(x/a)-\frac{\rho}{2a}\|x\|^2,
\qquad
\operatorname{prox}_{\lambda F}(x)=\operatorname{prox}_{\mu H}(x/a).
\]
Since \(H\) is proper, lower semicontinuous, and convex, \(H_\mu\) is continuously differentiable. Substituting
\(\nabla H_\mu(w)=\mu^{-1}(w-\operatorname{prox}_{\mu H}(w))\)
into the derivative of the preceding representation yields \eqref{eq:Moreau-gradient}.
For \(x,x'\in\mathbb R^n\), write \(d:=x-x'\) and \(p:=\operatorname{prox}_{\lambda F}(x)-\operatorname{prox}_{\lambda F}(x')\). The firm nonexpansiveness of \(\operatorname{prox}_{\mu H}\) gives \(\langle d,p\rangle\ge a\|p\|^2\), and therefore \(\|p\|\le a^{-1}\|d\|\). Consequently,
\[
\|d-p\|^2\le \|d\|^2+(1-2a)\|p\|^2
\le \max\{1,(1-a)^2/a^2\}\|d\|^2.
\]
The last inequality follows by dropping the second term when \(a\ge 1/2\) and using \(\|p\|\le a^{-1}\|d\|\) otherwise. By \eqref{eq:Moreau-gradient}, a Lipschitz constant for \(\nabla F_\lambda\) is
\(
L_\lambda=\max\left\{\lambda^{-1},\frac{\rho}{1-\lambda\rho}\right\};
\)
see also \cite{davis2019stochastic,drusvyatskiy2019efficiency}. For \(\rho>0\) and \(\lambda=1/(2\rho)\), this gives \(L_\lambda=2\rho\).

Finally, let \(\hat x:=\operatorname{prox}_{\lambda F}(x)\) and \(v:=\lambda^{-1}(x-\hat x)\). It follows from \eqref{eq:Moreau-gradient} that \(v=\nabla F_\lambda(x)\) and \(\|x-\hat x\|=\lambda\|\nabla F_\lambda(x)\|\). Since \(\bar F\) is \((\lambda^{-1}-\rho)\)-strongly convex and \(\hat x\) is its minimizer, for all \(z\in\mathbb R^n\),
\[
F(z)+\frac{1}{2\lambda}\|z-x\|^2
\ge F(\hat x)+\frac{1}{2\lambda}\|\hat x-x\|^2
+\frac12(\lambda^{-1}-\rho)\|z-\hat x\|^2.
\]
Using \(\frac{1}{2\lambda}\|z-x\|^2-\frac{1}{2\lambda}\|\hat x-x\|^2
=\frac{1}{2\lambda}\|z-\hat x\|^2-\langle v,z-\hat x\rangle\) and rearranging yields
\[
F(z)\ge F(\hat x)+\langle v,z-\hat x\rangle
-\frac{\rho}{2}\|z-\hat x\|^2.
\]
Thus, \(v\in\partial F(\hat x)\) and
\(\operatorname{dist}(0,\partial F(\hat x))\le \|v\|=\|\nabla F_\lambda(x)\|\).
This completes the proof.
\end{proof}

\subsection{Proof of Lemma~\ref{lem:proxrepresent}}\label{subsec:proof_lem_proxrepresent}
\begin{proof}
By the optimality condition for \(\hat x^k=\operatorname{prox}_{\lambda F}(x^k)\) and the subdifferential sum rule established in Section~\ref{subsec:Aloassum},
\[
\lambda^{-1}(x^k-\hat x^k)\in\partial F(\hat x^k)
=\partial\Phi(\hat x^k)+\partial\nu(\hat x^k).
\]
Hence, there exist \(s^k\in\partial\Phi(\hat x^k)\) and \(q^k\in\partial\nu(\hat x^k)\) satisfying
\[
\lambda^{-1}(x^k-\hat x^k)=s^k+q^k.
\]
Since \(q^k\in\partial\nu(\hat x^k)\), proximal optimality gives \(\hat x^k=\operatorname{prox}_{\eta_x\nu}(\hat x^k+\eta_xq^k)\) for any \(\eta_x>0\). Substituting
\[
\begin{aligned}
\hat x^k+\eta_xq^k
&=\hat x^k+\eta_x\bigl(\lambda^{-1}(x^k-\hat x^k)-s^k\bigr)\\
&=\eta_x\lambda^{-1}x^k-\eta_xs^k+(1-\eta_x\lambda^{-1})\hat x^k
\end{aligned}
\]
proves \eqref{eq:moreau-prox-representation}. Combining this representation with \eqref{eq:xproxgrad} and the nonexpansiveness of the proximal mapping yields
\[
\|x^{k+1}-\hat x^k\|
\leq\|(1-\eta_x\lambda^{-1})(x^k-\hat x^k)-\eta_x(\tilde v^k-s^k)\|,
\]
which proves \eqref{eq:xk1-hatk-bound}. Taking \(\lambda=1/(2\rho)\) gives \eqref{eq:xk1-hatk-bound-lambda}.
\end{proof}

\section{Comparison with exact evaluations}\label{app:exact-oracle}
\begin{corollary} \label{cor:exact-oracle}
Let Assumptions~\ref{assum:gmeansqlip}--\ref{assum:nulip} hold, and suppose that \(D_y>0\). Assume that \(g(x)\), \(\nabla g(x)\), \(\nabla_u f(g(x),y)\), and \(\nabla_y f(g(x),y)\) can be evaluated exactly. Consider the deterministic version of Algorithm~\ref{alg:CSCPG} with \(x^0\in\operatorname{dom}\nu\), \(y^0\in C\), \(u^{k+1}=g(x^k)\), \(v^k=\nabla g(x^k)^\top\nabla_u f(g(x^k),y^k)\), \(w^k=\nabla_y f(g(x^k),y^k)\), and
\[
x^{k+1}
= \operatorname{prox}_{\eta_x\nu}
(x^k-\eta_x v^k),
\qquad
y^{k+1}
= \operatorname{prox}_{\eta_y(r+\iota_{\mathcal Y})}(y^k+\eta_y w^k).
\]
Take a positive common weak convexity bound \(\rho\) as in Theorem~\ref{theo:constant-batch-bound}. Let \(\lambda=1/(2\rho)\), \(0<\eta_y\leq1/(2L_f)\), \(0<\eta_x\leq1/(2\rho)\), and set
\[
A_{\rm det}:=\ell_f\ell_g(\ell_f\ell_g+L_\nu),\qquad
S:=\left\lceil\frac{D_y}{\sqrt{A_{\rm det}\eta_x\eta_y}}\right\rceil.
\]
For any positive multiple \(K\) of \(S\), we have
\begin{equation}\label{eq:exact-average-bound}
\begin{aligned}
\frac1K\sum_{k=1}^K\|\nabla F_\lambda(x^k)\|^2
&\leq\frac{4\Delta_\lambda}{K\eta_x}+12\rho D_y\sqrt{\frac{A_{\rm det}\eta_x}{\eta_y}}
+16\rho A_{\rm det}\eta_x+32\rho\eta_x\ell_f^2\ell_g^2,
\end{aligned}
\end{equation}
where \(\Delta_\lambda:=F_\lambda(x^1)-F^*\leq F(x^0)-F^*+\rho\eta_x^2(\ell_f\ell_g+L_\nu)^2\).
Fix \(0<\eta_y\leq1/(2L_f)\) and take
\[
\eta_x=\frac{c_x\epsilon^4\eta_y}{\rho^2D_y^2A_{\rm det}},\qquad
K=S\left\lceil\frac{C_K\epsilon^{-6}}{S}\right\rceil.
\]
For sufficiently small \(c_x>0\) and sufficiently large \(C_K>0\), drawing \(\tau\) uniformly from \(\{1,\ldots,K\}\) gives
\[
\mathbb E_\tau\|\nabla F_\lambda(x^\tau)\|^2
=\frac1K\sum_{k=1}^K\|\nabla F_\lambda(x^k)\|^2\leq\epsilon^2
\]
for all sufficiently small \(\epsilon>0\). The expectation is taken only over \(\tau\).
\end{corollary}

\begin{proof}
Since \(\|v^k\|\leq\ell_f\ell_g\), nonexpansiveness of the proximal mapping and Assumption~\ref{assum:nulip} give
\(
\|x^{k+1}-x^k\|\leq\eta_x(\ell_f\ell_g+L_\nu).
\)
Evaluating the Moreau envelope at \(x^1\) with trial point \(x^0\) yields the stated bound on \(\Delta_\lambda\). With exact evaluations, the tracking and sampling errors vanish. Applying the deterministic estimates in the proofs of Lemmas~\ref{lem:variance-sensitive}--\ref{lem:deltabound} gives
\[
\begin{aligned}
F_\lambda(x^{k+1})
\leq F_\lambda(x^k)+2\rho\eta_x\Delta_k
-\frac{\eta_x}{4}\|\nabla F_\lambda(x^k)\|^2
+8\rho\eta_x^2\ell_f^2\ell_g^2.
\end{aligned}
\]
Similarly, for any \(y\in C\), the one-step ascent estimate reduces to
\[
\mathcal L(x^k,y)-\mathcal L(x^k,y^{k+1})
\leq
\frac{1}{2\eta_y}
\left( \|y-y^k\|^2-\|y-y^{k+1}\|^2 \right).
\]
Following the same block argument as in Theorem~\ref{theo:constant-batch-bound}, with
\(s=jS\) on each block
\(\{jS+1,\ldots,(j+1)S\}\), gives
\[
\frac1K\sum_{k=1}^K\|\nabla F_\lambda(x^k)\|^2
\leq\frac{4\Delta_\lambda}{K\eta_x}
+8\rho A_{\rm det}\eta_x(S+1)
+\frac{4\rho D_y^2}{\eta_yS}
+32\rho\eta_x\ell_f^2\ell_g^2.
\]
Using \(D_y/\sqrt{A_{\rm det}\eta_x\eta_y}\leq S\leq 1+D_y/\sqrt{A_{\rm det}\eta_x\eta_y}\) yields \eqref{eq:exact-average-bound}.

With the stated choice of \(\eta_x\), the second term in \eqref{eq:exact-average-bound} is \(12\sqrt{c_x}\,\epsilon^2\). Choose \(c_x\) so that \(12\sqrt{c_x}\leq1/3\). For sufficiently small \(\epsilon\), the step size restriction holds and the last two terms sum to at most \(\epsilon^2/3\), since both are \(\mathcal O(\epsilon^4)\). As \(\Delta_\lambda\) is uniformly bounded and \(K\geq C_K\epsilon^{-6}\), choosing \(C_K\) sufficiently large makes the first term at most \(\epsilon^2/3\). Finally, \(S=\Theta(\epsilon^{-2})\), so rounding preserves \(K=\Theta(\epsilon^{-6})\).
\end{proof}

\end{appendices}

\bibliography{ref}

\end{document}